\documentclass{amsart}
\usepackage{amsfonts,amssymb}
\usepackage{enumerate,graphicx}
\usepackage{caption}
\usepackage{subcaption}
\usepackage[square,numbers]{natbib}
\usepackage{mathrsfs,bbm}
\usepackage{float}
\usepackage{tikz,tikzscale,tikz-cd}
\usepackage{multirow,xparse,fp}
\usepackage{environ}
\usepackage{amstext}
\usepackage{hyperref}
\usepackage{diagbox}
 \usepackage[pagewise]{lineno}
\usepackage{comment}
\usepackage{makecell}
\usepackage{multirow} 
\usepackage{soul} 
\newtheorem{theorem}{Theorem}[section]

\newtheorem{proposition}[theorem]{Proposition}
\newtheorem{corollary}[theorem]{Corollary}
\newtheorem{lemma}[theorem]{Lemma}

\theoremstyle{definition}

\newtheorem{example}[theorem]{Example}

\numberwithin{equation}{section}
\allowdisplaybreaks[4]

\begin{document}
\title{Measures of Maximal Entropy for Markov tree-shifts}

\author{Jung-Chao Ban$^{1,2}$}
\thanks{1.Department of Mathematical Sciences, National Chengchi University, Taipei 11605, Taiwan, ROC; jcban@nccu.edu.tw}
\thanks{2.Math. Division, National Center for Theoretical Science, National Taiwan University, Taipei 10617, Taiwan. ROC.}

\author{Guan-Yu Lai$^{3}$}
\thanks{3.Department of Natural Science in the Center for General Education, Chang Gung University, Taoyuan 333323, Taiwan, ROC; gylai@cgu.edu.tw}

\author{Cheng-Yu Tsai$^{1,4}$}
\thanks{4.Author to whom correspondence should be addressed: 111751501@nccu.edu.tw}


\date{}

\baselineskip=1.2\baselineskip
\maketitle
\begin{abstract}
We study measures of maximal entropy for totally transitive Markov tree-shifts whose generator matrix has no zero row or column and has spectral radius one. Using measure-theoretic entropy normalized by the size of finite subtrees, we construct Markov measures of maximal entropy. We also characterize these measures within the class whose transition matrices depend only on the generator, in terms of their transition matrices on the sinks. Finally, under suitable positivity and transitivity assumptions, we prove that the escape rate through a hole equals the difference between the topological entropies of the original and survivor systems.
\end{abstract}

\section{Introduction}

Thermodynamic formalism provides a unified framework for describing the statistical behavior of a dynamical system through the interaction between its topological complexity and its invariant probability measures. Entropy plays a central role in this framework. Topological entropy measures the exponential growth of distinguishable orbit patterns, whereas measure-theoretic entropy quantifies the asymptotic production of information with respect to a given invariant measure \cite%
{adler1965topological,walters1982introduction}. For a continuous transformation $f\colon X\rightarrow X$ of a compact metric space, we write $h(X)$, $h_\mu(X)$, and $P(X,\varphi)$ for the topological entropy, measure-theoretic entropy of measure $\mu$, and pressure, respectively. The $h(X)$ and $h_{\mu}(X)$ are connected by the variational principle
\begin{equation*}
h(X)=\sup_{\mu\in\mathcal{M}_f(X)}h_\mu(X),
\end{equation*}%
where $\mathcal{M}_f(X)$ denotes the set of all $f$-invariant Borel probability measures on $X$. More generally, thermodynamic formalism studies the pressure
\begin{equation*}
P(X,\varphi)=\sup_{\mu\in\mathcal{M}_f(X)}
\left(h_\mu(X)+\int_X\varphi\,d\mu\right)
\end{equation*}%
for a continuous potential $\varphi$, together with the invariant measures that attain the supremum \cite%
{ruelle2004thermodynamic,walters1982introduction}. When $\varphi=0$, these measures are precisely the \emph{measures of maximal entropy} (MMEs). Because they realize the topological complexity of the underlying system, their existence, characterization, and uniqueness or nonuniqueness are fundamental problems in thermodynamic formalism.

In one-dimensional symbolic dynamics, this variational framework becomes particularly explicit for an irreducible shift of finite type $X_B$ defined by a finite binary matrix $B$ \cite{lind1995introduction}. Its Parry measure $\mu_P$ is a fully supported invariant Markov measure and satisfies
\begin{equation*}
h_{\mu_P}(X_B)=\log\rho(B)=h(X_B),
\end{equation*}%
where $\rho(B)$ denotes the spectral radius of $B$. It is the unique measure of maximal entropy for $X_B$ \cite%
{kitchens1998symbolic,parry1964intrinsic}. These properties provide the classical one-dimensional benchmark for the tree-indexed construction below.

The preceding one-dimensional picture changes substantially when symbolic dynamics is considered over $\mathbb{Z}^d$. Let $X\subseteq A^{%
\mathbb{Z}^d}$ be a $\mathbb{Z}^d$-subshift, and let $\sigma=(\sigma^{%
\mathbf{n}})_{\mathbf{n}\in\mathbb{Z}^d}$ denote the shift action. Both topological and measure-theoretic entropy are then normalized over growing $d$-dimensional boxes rather than over intervals. Misiurewicz established the corresponding variational principle for continuous $\mathbb{Z}_+^d$%
-actions on compact spaces. Applied to the restriction of a $\mathbb{Z}^d$%
-action to its positive cone, this principle gives
\begin{equation*}
h(X)=\sup_{\mu\in\mathcal{M}_\sigma(X)}h_\mu(X),
\end{equation*}%
where $\mathcal{M}_\sigma(X)$ denotes the set of Borel probability measures on $X$ that are invariant under the $\mathbb{Z}^d$ shift action. More generally, Misiurewicz's result identifies topological pressure with the supremum of
measure-theoretic pressure over invariant measures \cite%
{misiurewicz1976short}. For a $\mathbb{Z}^d$-subshift over a finite alphabet, $\mathcal{M}_\sigma(X)$ is compact in the weak$^\ast$ topology, the measure-theoretic entropy map $\mu\mapsto h_\mu(X)$ is upper semicontinuous, and an MME exists. Such an MME need not be unique or explicitly describable.

Tree-shifts are symbolic systems whose configurations are indexed by the vertices of a rooted tree \cite%
{aubrun2012tree,ban2017mixing,petersen2018tree}. Let $\Sigma$ be a finite set of generators, and let $M$ be a binary matrix defining the rooted Cayley tree $\Sigma_M^*$ consisting of $M$-admissible words. For each $i\in\Sigma$, let $R_i$ be a
proper relation on a finite label alphabet $A$, meaning that every label has an $R_i$-successor, and let $A_i$ be its binary adjacency matrix (the precise definitions are given in Section \ref{sec: tree-shifts}). The corresponding \emph{Markov tree-shift} $T\subseteq A^{\Sigma_M^*}$ consists of the labelings that satisfy $R_i$ along every edge in direction $i$. Such a system may be viewed as structurally intermediate between a one-sided shift and a multidimensional shift over $\mathbb{N}^d$: the
restriction to each infinite ray has a one-dimensional symbolic structure, whereas the simultaneous presence of many forward rays produces a higher-dimensional, generally noncommutative geometry. If $\Sigma_M^{\leq n}$ is the finite subtree of vertices of length at most $n$, the \emph{topological entropy} is defined by
\begin{equation*}
h(T):=\limsup_{n\rightarrow\infty}
\frac{\log|T_{\Sigma_M^{\leq n}}|}{|\Sigma_M^{\leq n}|},
\end{equation*}%
where $T_{\Sigma_M^{\leq n}}$ denotes the set of admissible patterns on $\Sigma_M^{\leq n}$. Entropy
definitions, existence questions, and computational methods for tree-shifts have been developed from several complementary viewpoints \cite%
{ban2017treeshifts,petersen2018tree,petersen2020entropy}. In recent work, Ban, Lai, and Tsai obtained an exact topological entropy formula for a distinguished class of Markov tree-shifts. When every row and column of $M$ is nonzero, $\rho(M)=1$, and $T$ is totally transitive, each sink (component) of the generator graph is a directed cycle, and the topological entropy is a weighted sum of the logarithms of the spectral radii of the corresponding cyclic products \cite[Theorem~1.3]{ban2026monoid}. The availability of such a closed formula is exceptional in higher-dimensional symbolic dynamics. Indeed, Hochman and Meyerovitch proved that the entropies
of multidimensional shifts of finite type are precisely the nonnegative right recursively enumerable real numbers, so these entropies need not be computable in general \cite{hochman2010characterization}. Much of the
higher-dimensional theory concerns approximation under additional structural or mixing hypotheses \cite{marcus2013approximating,pavlov2011perturbations}.

We develop a measure-theoretic entropy theory based on the topological entropy formula in \cite{ban2026monoid}. Assume that the generator matrix $M$ has no zero row or column, $\rho(M)=1$, and the Markov tree-shift $T$ is totally transitive. For each cyclic sink $S_\ell$ with index set
$I_{S_\ell}=\{j_{\ell,1},\ldots,j_{\ell,|S_\ell|}\}$, let $\mathrm p_\ell$ be the limiting normalized proportion of
nonroot vertices whose incoming generator lies in $I_{S_\ell}$, let
$M_\ell=A_{j_{\ell,1}}\cdots A_{j_{\ell,|S_\ell|}}$, and let $P_{j_{\ell,s}}$ be the transition matrices defined in
Equation (\ref{eq:pm}). For a Borel probability measure $\nu$ on $T$, let $H_\nu(\Sigma_M^{\leq n})$ denote the measure-theoretic entropy of its distribution on the depth-$n$ subtree, and set
\begin{equation*}
\underline h_\nu(T):=\liminf_{n\rightarrow\infty}
\frac{H_\nu(\Sigma_M^{\leq n})}{|\Sigma_M^{\leq n}|},\qquad
\overline h_\nu(T):=\limsup_{n\rightarrow\infty}
\frac{H_\nu(\Sigma_M^{\leq n})}{|\Sigma_M^{\leq n}|}.
\end{equation*}%
The paper calls $\nu$ a \emph{measure of maximal entropy} when both quantities equal $h(T)$; no invariance condition is imposed. Theorem \ref{thm:canonical-maximal-entropy} proves that every direction-dependent Markov measure $\mu$ obtained from the sink matrices $P_{j_{\ell,s}}$, an arbitrary root distribution, and arbitrary admissible transition matrices outside the sinks satisfies
\begin{equation*}
\underline h_\mu(T)=\overline h_\mu(T)=h(T).
\end{equation*}%
This provides an explicit analogue of the Parry construction \cite{kitchens1998symbolic,parry1964intrinsic} and goes beyond the abstract existence statement furnished by higher-dimensional variational theory \cite{misiurewicz1976short}. Neither invariance nor full support is required, and the condition of attaining maximal entropy does not determine the root or nonsink component. The proof requires decomposing measure-theoretic entropy over a branching family of edges, proving that the normalized nonsink contribution vanishes, and telescoping the eigenvector terms along sink chains with uniformly bounded endpoint errors.

Theorem \ref{thm:direction-dependent-maximizers} gives the converse within the entire class of direction-dependent Markov measures. For a Markov measure $\nu$ with admissible matrices $\widehat P_i$ as defined in Section \ref{sec:canonical-setting},
\begin{equation*}
\begin{aligned}
\overline h_\nu(T)=h(T) \quad\Longleftrightarrow\quad
&\widehat P_{j_{\ell,s}}=P_{j_{\ell,s}}\\
&\text{whenever }\mathrm p_\ell>0
\text{ and }1\leq s\leq|S_\ell|.
\end{aligned}
\end{equation*}%
Under this condition, the measure-theoretic entropy limit exists and equals $h(T)$. If $\mathrm p_\ell>0$ and $\widehat P_{j_{\ell,s}}\neq P_{j_{\ell,s}}$ for some $s$, then some
$\delta_\ell>0$ satisfies
\begin{equation*}
\overline h_\nu(T)\leq h(T)-\mathrm p_\ell\delta_\ell<h(T).
\end{equation*}%
Thus, the positive-weight sink components are rigid, whereas the root distribution, the matrices associated with nonsink components, and those corresponding to zero-weight sinks remain unconstrained. Corollary \ref{cor:positive-weight-rigidity} accordingly gives infinitely many distinct Markov measures of maximal entropy within this class whenever $|A|\geq2$, without
imposing invariance. This differs from both the uniqueness of the invariant Parry measure in the irreducible one-dimensional setting and the nonuniqueness of invariant measures that can occur in certain $\mathbb{Z}^d$-shifts \cite{burton1994nonuniqueness}. The main difficulty in the converse is to turn a local mismatch on one sink into a uniform deficit in measure-theoretic entropy, independently of the entrance distribution, starting index, and length of the finite sink segment.

The final result concerns open systems. Introducing a hole forbids a selected collection of otherwise allowed transitions, and the escape rate measures the exponential loss of mass in the set of configurations that avoid the forbidden transitions \cite{pianigiani1979expanding}. For one-dimensional irreducible shifts, escape-rate formulas have been obtained for the Parry measure and for more general Markov measures; in the Parry case, the formula becomes a difference of topological entropies \cite{agarwal2026escape,cheriyath2023subshifts}. Related results for $\mathbb{N}^d$ shifts use strip approximations and transfer matrices \cite{ban2025escape}.

Let $\mu$ be a measure of the form considered in Theorem \ref{thm:canonical-maximal-entropy} whose root distribution and allowed nonsink transitions satisfy the full-support condition in Equation (\ref{eq:nonsink-full-support}). For each $i\in\Sigma$, let $\widetilde R_i\subseteq R_i$ be a restricted relation in which every label has a successor, define $H_i=R_i\setminus\widetilde R_i$ as the corresponding holes, and let $\widetilde T$ be the survivor tree-shift. Set $H:=\{H_i:i\in\Sigma\}$. If $\widetilde T$ is totally transitive, Theorem \ref{thm:escape-rate} proves that the lower and upper escape rates coincide and
\begin{equation*}
\rho_\mu(H)=h(T)-h(\widetilde T).
\end{equation*}%
Writing $\widetilde A_i$ for the matrix of $\widetilde R_i$ and $\widetilde M_\ell=\widetilde A_{j_{\ell,1}}\cdots\widetilde A_{j_{\ell,|S_\ell|}}$, Corollary \ref{cor:escape-rate-formula} gives the explicit spectral form
\begin{equation*}
\rho_\mu(H)=\sum_{\ell=1}^{m}\frac{\mathrm p_\ell}{|S_\ell|}
\log\frac{\rho(M_\ell)}{\rho(\widetilde M_\ell)}.
\end{equation*}%
Theorem \ref{thm:escape-rate} extends the one-dimensional identities in \cite[Theorem 2.1]{cheriyath2023subshifts} and \cite[Corollary 3.5]{agarwal2026escape} to rooted trees with Markov constraints. The normalization is by
$|\Sigma_M^{\leq n}|$, and the holes may depend on the generator. The existence of the limit is not a formal consequence of nested survivor sets. It requires
uniform exponential bounds on the measure of every admissible cylinder and separate estimates for the survivor-pattern counts.

The paper is organized as follows. Section \ref{sec:main-results} introduces the setting and states the main results. Section \ref{sec:canonical-proof} proves the measure construction and computes its measure-theoretic entropy. Section \ref{sec:Markov-rigidity} characterizes the Markov measures of maximal entropy. Section \ref{sec: escape rate} proves the escape-rate formula and gives examples.

\section{Setting and main results}\label{sec:main-results}

We first construct a Markov measure whose measure-theoretic entropy equals $h(T)$. We then characterize the transition matrices for which a Markov measure has this property. Finally, by removing some allowed transitions, we introduce a hole and determine its escape rate with respect to the constructed measure. These are the three main results of the paper. Their proofs are deferred to Sections~\ref{sec:canonical-proof}--\ref{sec: escape rate}.

\subsection{Markov tree-shifts}\label{sec: tree-shifts}

We begin by recalling the setting of Markov tree-shifts introduced in \cite{ban2026monoid}. Since the measure construction in the next subsection and the analysis of escape rates in Section \ref{sec: escape rate} rely on this framework, we collect here the definitions and notation that will be used throughout the paper.

Let $\Sigma=\{1,\ldots,d\}$ be a finite alphabet. For each $n\geq1$, let $\Sigma^n$ denote the set of all words of length $n$ over $\Sigma$, and let $\Sigma^0:=\{\epsilon\},$ where $\epsilon$ denotes the empty word. We define $\Sigma^*:=\bigcup_{n=0}^{\infty}\Sigma^n.$ For $w\in\Sigma^n$, we write $|w|=n$ for the length of $w$, and set $|\epsilon|=0$.

Let $M=(M_{i,j})_{i,j\in\Sigma}$ be a binary matrix indexed by $\Sigma$. Throughout the paper, we assume that every row and column of $M$ has positive sum. For $n\geq1$, define
$$
\Sigma_M^n
:=\left\{
i_1\cdots i_n\in\Sigma^n:
M_{i_k,i_{k+1}}=1
\text{ for }1\leq k\leq n-1
\right\},
$$ and set $\Sigma_M^0:=\{\epsilon\}.$ We then write $\Sigma_M^*
:=\bigcup_{n=0}^{\infty}\Sigma_M^n.$ The set $\Sigma_M^*$ is equipped with a binary operation $\bullet:\Sigma_M^*\times\Sigma_M^*\longrightarrow\Sigma_M^*$ defined, for $u=i_1\cdots i_n\in\Sigma_M^n
$ and $
v=j_1\cdots j_m\in\Sigma_M^m, ~n,m\geq1,$ by
$$
u\bullet v
=
\begin{cases}
uv, & M_{i_n,j_1}=1,\\
u, & M_{i_n,j_1}=0,
\end{cases}
$$
and $\epsilon\bullet w=w\bullet\epsilon=w$ for all $w\in\Sigma_M^*.$ For $n\geq0$, we also define $\Sigma_M^{\leq n}
:=
\bigcup_{k=0}^{n}\Sigma_M^k.$

We regard $\Sigma_M^*$ as a countable rooted tree with root $\epsilon$. For $v,w\in\Sigma_M^*$, we write $v\preceq w$ if $v$ is a prefix of $w$, that is, if there exists $u\in\Sigma_M^*$ such that $vu=w$, and write $v\prec w$ if $v\preceq w$ and $v\neq w$. In this case, $v$ is called a \emph{predecessor} of $w$. For $v\in\Sigma_M^*$, if $vi\in\Sigma_M^*$ for some $i\in\Sigma$, then $vi$ is called an \emph{immediate successor} of $v$. A \emph{subtree} is a nonempty subset $K\subseteq\Sigma_M^*$ such that
$$
w\in K \quad\Longrightarrow\quad
v\in K\text{ for every }v\preceq w.
$$
In particular, $\epsilon\in K$ for every subtree $K$, and $\Sigma_M^{\leq n}$ is a finite subtree of $\Sigma_M^*$ for every $n\geq0$.

Let $A$ be a nonempty finite set of labels. For a relation $R\subseteq A\times A$ and $a\in A$, define
$$
R(a):=\{b\in A:(a,b)\in R\}.
$$
We say that $R$ is \emph{proper} if $R(a)\neq\emptyset$ for every $a\in A$. Let $\mathcal R=\{R_i:i\in\Sigma\}$ be a family of proper relations on $A$. For each $i\in\Sigma$, let $A_i$ be the $0$-$1$ matrix indexed by $A$ corresponding to $R_i$, defined by
$$
A_i(a,b)=1
\quad\Longleftrightarrow\quad
(a,b)\in R_i,
\qquad a,b\in A.
$$

For a subtree $K\subseteq\Sigma_M^*$, define
$$
T_K:=\left\{
u\in A^K:
(u_w,u_{wi})\in R_i
\text{ whenever }w,wi\in K
\right\},
$$
where $u_w:=u(w)$ for $w\in K$. An element of $T_K$ is called an \emph{admissible pattern} on $K$. For $K=\Sigma_M^*$, we write $T:=T_{\Sigma_M^*}.$ Thus,
$$
T
=
\left\{
t\in A^{\Sigma_M^*}:
(t_w,t_{wi})\in R_i
\text{ whenever }w,wi\in\Sigma_M^*
\right\},
$$
and we call $T$ the \emph{Markov tree-shift} associated with the family $\mathcal R$.

For each $n\geq0$, the set $T_{\Sigma_M^{\leq n}}$ consists of all admissible patterns of $T$ on the finite subtree $\Sigma_M^{\leq n}$. For $u\in T_{\Sigma_M^{\leq n}}$, the corresponding \emph{cylinder set} is defined by
$$
[u]
:=
\left\{
t\in T:
t|_{\Sigma_M^{\leq n}}=u
\right\}.
$$

The number $\left|T_{\Sigma_M^{\leq n}}\right|$ therefore counts the admissible patterns of $T$ on $\Sigma_M^{\leq n}$. We define the \emph{topological entropy} of $T$ by
$$
h(T)
:=
\limsup_{n\to\infty}
\frac{\log\left|T_{\Sigma_M^{\leq n}}\right|}
{\left|\Sigma_M^{\leq n}\right|}.
$$

From this point onward, we assume that $\rho(M)=1$, where $\rho(M)$ denotes the spectral radius of $M$. The topological entropy of Markov tree-shifts in this setting was studied in \cite{ban2026monoid}. Since both the topological entropy formula obtained there and the measure constructed in the next subsection are described in terms of the sinks of $M$, we recall the relevant notation below.

Let $S_1,\ldots,S_m$ be the sinks of $M$. For each $1\leq \ell\leq m$, let $I_{S_\ell}$ be the index set of $S_\ell$, written 
$$
I_{S_\ell}=\{j_{\ell,1},\ldots,j_{\ell,|S_\ell|}\}\quad\text{and}\quad I_{S}=\bigcup_{\ell=1}^m I_{S_\ell}.
$$
Since $\rho(M)=1$, each sink $S_\ell$ is a cycle. More precisely, we arrange the indices in $I_{S_\ell}$ so that
$$
M_{j_{\ell,s},j_{\ell,s+1}}=1
\quad\text{for }1\leq s\leq |S_\ell|-1,
\quad \text{and}\quad
M_{j_{\ell,|S_\ell|},j_{\ell,1}}=1,
$$
while all other entries of the submatrix $S_\ell$ are zero.

To keep track of when an admissible word enters a sink, for $1\leq \ell\leq m$ and $1\leq k\leq n$, define

$$
\Sigma_M^{n;k,\ell}
:=
\left\{
i_1\cdots i_n\in\Sigma_M^n:
i_k\in I_{S_\ell}
\text{ and }
i_q\notin I_{S_\ell}
\text{ for }1\leq q<k
\right\}.
$$
Thus, $\Sigma_M^{n;k,\ell}$ consists of all words in $\Sigma_M^n$ that first enter the sink $S_\ell$ at the $k$th position. Since $S_\ell$ is a sink, if $i_1\cdots i_n\in\Sigma_M^{n;k,\ell}$, then $i_q\in I_{S_\ell}$ for all $k\leq q\leq n$. For $1\leq r\leq |S_\ell|$, define
$$
\Sigma_M^{n;k,\ell,r}
:=
\left\{
i_1\cdots i_n\in\Sigma_M^{n;k,\ell}:
i_k=j_{\ell,r}
\right\}.
$$
That is, $\Sigma_M^{n;k,\ell,r}$ consists of the words in $\Sigma_M^{n;k,\ell}$ whose first entry into $S_\ell$ occurs at $j_{\ell,r}$. Clearly, $\Sigma_M^{n;k,\ell}
=\bigcup_{r=1}^{|S_\ell|}
\Sigma_M^{n;k,\ell,r},$ where the union is disjoint.

The sets defined above allow us to identify the portions of $\Sigma_M^{\leq n}$ associated with the individual sinks. In the present spectral-radius-one setting, the edges outside the sinks and the endpoints of the corresponding sink chains have zero normalized density. Thus, the asymptotic contribution of each sink is determined by the proportion of vertices associated with that sink. The counting results recalled in Section~\ref{sec:geometry-counts} justify the limits defining the following weights.

For each sink $S_\ell$, define $\mathrm p_\ell$ by
$$
\mathrm p_\ell
:=
\lim_{n\to\infty}
\frac{
\sum_{i\in\Sigma}\sum_{j\in I_{S_\ell}}(M^n)_{i,j}
}{
\sum_{q=1}^m
\sum_{i\in\Sigma}\sum_{j\in I_{S_q}}(M^n)_{i,j}
}
=
\lim_{n\to\infty}
\frac{
\sum_{k=1}^{n}
|\Sigma_M^{n;k,\ell}|(n-k+1)
}{
|\Sigma_M^{\leq n}|
},
$$
where the counting results of \cite[Lemma 3.3 and the proof of Theorem 1.3]{ban2026monoid}, recalled in Section~\ref{sec:geometry-counts}, ensure that both limits exist and are equal.

For each $1\leq \ell\leq m$, define $M_\ell:=A_{j_{\ell,1}}A_{j_{\ell,2}}\cdots A_{j_{\ell,|S_\ell|}}.$ Throughout the remainder of this paper, we assume that $T$ is totally transitive (TT)\footnote{
$T$ is totally transitive if and only if $A_{i_1}\cdots A_{i_k}$ is irreducible for every $k\geq1$ and every
$i_1\cdots i_k\in\Sigma_M^k$ satisfying $M_{i_k,i_1}=1$; see \cite[Theorem 1.1]{ban2026monoid}.}. Since $\rho(M)=1$, \cite[Theorem 1.1]{ban2026monoid} shows that TT is equivalent to strong irreducibility (SI), and hence to Property (H3): there exists $N_0\geq1$ such that
$$
A_{i_1}\cdots A_{i_k}>0
\quad\text{for every }i_1\cdots i_k\in\Sigma_M^k\text{ with }k\geq N_0.
$$
In particular, sufficiently high powers of every cyclic rotation of the product defining $M_\ell$ are positive. Under these assumptions, the topological entropy formula established in \cite[Theorem 1.3]{ban2026monoid} gives
$$
h(T)
=
\sum_{\ell=1}^{m}
\frac{\mathrm p_\ell}{|S_\ell|}
\log\rho(M_\ell).
$$

This formula identifies the topological entropy contribution of each sink. It suggests that one should choose the transition matrices along the sink paths so that the resulting Markov measure realizes $h(T)$. The first theorem makes this precise.

\subsection{Construction of a measure of maximal entropy}\label{sec:canonical-setting}

We first describe the Markov measures considered in this paper. Let $q_\epsilon$ be any probability vector on $A$, and, for each $i\in\Sigma$, let $\widehat P_i$ be a stochastic matrix such that
\[
 \widehat P_i(a,b)>0\quad\Longrightarrow\quad A_i(a,b)=1.
\]
For $u\in T_{\Sigma_M^{\leq n}}$, set
\[
 \nu([u]):=q_\epsilon(u_\epsilon)
 \prod_{k=0}^{n-1}\prod_{\substack{w\in\Sigma_M^k\\wi\in\Sigma_M^{k+1}}}
 \widehat P_i(u_w,u_{wi}).
\]
These weights define a Borel probability measure on $T$, as proved in Proposition~\ref{prop:competing-Markov-construction}. The root distribution may have zero entries, and the matrices may assign zero probability to allowed transitions. We use $\widehat P_i$ and $\nu$ for these general choices. We next specify matrices $P_i$ and a measure $\mu$ whose measure-theoretic entropy equals $h(T)$.

For each $1\leq\ell\leq m$, let $\lambda_\ell:=\rho(M_\ell)^{1/|S_\ell|}.$ Since $T$ is TT and $\rho(M)=1$, $M_\ell$ is primitive. Hence, by the Perron-Frobenius theorem, there exist positive right and left Perron eigenvectors $\mathrm{r}_\ell$ and $\mathrm{l}_\ell$, respectively, satisfying
\begin{equation}\label{eq:ev for M}
M_\ell\mathrm {r}_\ell
=
\lambda_\ell^{|S_\ell|}\mathrm {r}_\ell,
\qquad
\mathrm {l}_\ell M_\ell
=
\lambda_\ell^{|S_\ell|}\mathrm {l}_\ell.
\end{equation}
We normalize them so that $\mathrm{l}_\ell\mathrm {r}_\ell=1.$

Choose vectors $\mathrm r_{\ell,s}$ and $\mathrm l_{\ell,s}$ satisfying
$$
A_{j_{\ell,s}}\mathrm{r}_{\ell,s+1}
=
\lambda_\ell\mathrm{r}_{\ell,s},
\qquad
\mathrm{l}_{\ell,s}A_{j_{\ell,s}}
=
\lambda_\ell\mathrm{l}_{\ell,s+1}.
$$
Here $\mathrm r_{\ell,1}=\mathrm r_\ell$, $\mathrm l_{\ell,1}=\mathrm l_\ell$, and the indices are periodic with period $|S_\ell|$. The normalization is
$$
\mathrm l_{\ell,s}\mathrm r_{\ell,s}=1
\qquad(1\leq s\leq|S_\ell|).
$$
Section \ref{sec:PF-details} gives the recursive construction and verifies that these vectors are positive and satisfy the relations above. The matrices defined below are also shown there to be stochastic.

For each $i\notin I_S$, choose an arbitrary stochastic matrix $P_i$ supported by $A_i$:
\[
 P_i(a,b)\geq0,\qquad \sum_{b\in A}P_i(a,b)=1,\qquad
 P_i(a,b)>0\Longrightarrow A_i(a,b)=1.
\]
The choice is fixed for each direction $i$ and used at every edge with that incoming generator. Zeros on allowed transitions are permitted. For $i=j_{\ell,s}\in I_{S_\ell}$, define
\begin{equation}\label{eq:pm}
 P_{j_{\ell,s}}(a,b)
 :=\frac{A_{j_{\ell,s}}(a,b)\mathrm r_{\ell,s+1}(b)}
 {\lambda_\ell\mathrm r_{\ell,s}(a)}.
\end{equation}
Choose any probability vector $p_\epsilon$ on $A$. In the general construction above, take $\widehat P_i=P_i$ and $q_\epsilon=p_\epsilon$. For $n\geq0$ and $u\in T_{\Sigma_M^{\leq n}}$, define
$$
\mu([u])
:=
p_\epsilon(u_\epsilon)
\prod_{k=0}^{n-1}
\prod_{\substack{w\in\Sigma_M^k\\ wi\in\Sigma_M^{k+1}}}
P_i(u_w,u_{wi}).
$$

For every choice of the root distribution and the matrices outside the sinks, Proposition~\ref{prop:competing-Markov-construction} gives the probability measure $\mu$ on $T$. The measure need not have full support when some root probabilities or allowed nonsink transitions are zero. This does not affect the conclusion of Theorem \ref{thm:canonical-maximal-entropy}. The root and each edge contribute at most $\log|A|$ to $H_\mu(\Sigma_M^{\leq n})$. Since the number of edges outside the sinks is $o(|\Sigma_M^{\leq n}|)$, their contribution together with that of the root, divided by $|\Sigma_M^{\leq n}|$, tends to zero as $n$ tends to infinity.

To determine whether this measure realizes the topological entropy of the tree-shift, we consider the \emph{measure-theoretic entropy} of its distributions on finite subtrees. For any Borel probability measure $\nu$ on $T$ and $n\geq0$, define
$$
H_\nu(\Sigma_M^{\leq n})
:=
-\sum_{u\in T_{\Sigma_M^{\leq n}}}
\nu([u])\log\nu([u]),
$$
with $0\log0=0$. We then define
$$
\overline h_\nu(T):=
\limsup_{n\to\infty}
\frac{H_\nu(\Sigma_M^{\leq n})}{|\Sigma_M^{\leq n}|},
\qquad
\underline h_\nu(T):=
\liminf_{n\to\infty}
\frac{H_\nu(\Sigma_M^{\leq n})}{|\Sigma_M^{\leq n}|}.
$$
If they coincide, their common value is denoted by $h_\nu(T)$. We call $\nu$ a \emph{measure of maximal entropy} if $\underline h_\nu(T)=\overline h_\nu(T)=h(T).$ No invariance condition is imposed here. The standard bound gives
$$
0\leq H_\nu(\Sigma_M^{\leq n})
\leq
\log|T_{\Sigma_M^{\leq n}}|,
\qquad
\underline h_\nu(T)\leq\overline h_\nu(T)\leq h(T).
$$

\begin{theorem}\label{thm:canonical-maximal-entropy}
Let $p_\epsilon$ be any probability vector on $A$. For each $i\notin I_S$, let $P_i$ be any stochastic matrix satisfying $P_i(a,b)=0$ whenever $A_i(a,b)=0$. For each sink, let $P_{j_{\ell,s}}$ be defined in Equation (\ref{eq:pm}). Then
$$
\underline h_\mu(T)=\overline h_\mu(T)=h(T).
$$
\end{theorem}

For instance, one may take $p_\epsilon(a)=1/|A|$ for every $a\in A$ and
$$
P_i(a,b)=\frac{A_i(a,b)}{\sum_c A_i(a,c)}
$$
for $i\notin I_S$.

The main idea of the proof is to decompose the measure-theoretic entropy into contributions from the edges. Along each sink chain, the logarithms of the eigenvector entries telescope, leaving a term proportional to the length of the chain together with a bounded endpoint error. The sink weights then yield $h_\mu(T)=h(T)$.

\subsection{Characterization of Markov measures of maximal entropy}\label{sec:Markov-main-setting}

We return to the general measure $\nu$ defined in Section~\ref{sec:canonical-setting}, allowing all transition matrices $\widehat P_i$ and the root distribution $q_\epsilon$ to vary. Theorem~\ref{thm:canonical-maximal-entropy} provides measures that realize the topological entropy of $T$ by specifying the transition matrices on every sink. The next theorem characterizes all such choices in this Markov class.

\begin{theorem}
\label{thm:direction-dependent-maximizers}
Let $\nu$ be the Markov measure defined in Section~\ref{sec:canonical-setting}, with arbitrary root distribution $q_\epsilon$ and admissible transition matrices $\widehat P_i$. Then
$$
\overline h_\nu(T)=h(T)
$$
if and only if
\begin{equation}\label{eq:positive-weight-Perron}
\widehat P_{j_{\ell,s}}=P_{j_{\ell,s}}
\quad\text{for every }\ell\text{ with }\mathrm p_\ell>0
\text{ and every }1\leq s\leq|S_\ell|.
\end{equation}
Whenever this condition holds,
$$
\underline h_\nu(T)=\overline h_\nu(T)=h(T).
$$
Moreover, if $\mathrm p_\ell>0$ and $\widehat P_{j_{\ell,s}}\neq P_{j_{\ell,s}}$ for some $s$, then there exists $\delta_\ell>0$, depending only on the transition matrices on $S_\ell$, such that
\begin{equation}\label{eq:strict-entropy-gap}
\overline h_\nu(T)\leq h(T)-\mathrm p_\ell\delta_\ell<h(T).
\end{equation}
\end{theorem}

Thus, the positive-weight sinks determine the transition matrices required to realize $h(T)$, while the root distribution and the admissible transition matrices outside the sinks and on sinks with $\mathrm p_\ell=0$ may be chosen arbitrarily. In particular, within this Markov class, the condition $\overline h_\nu(T)=h(T)$ already implies that the measure-theoretic entropy limit exists. Section \ref{sec:Markov-rigidity} proves these statements by comparing the transition matrices along each sink and deriving estimates that are independent of the initial distribution.

\subsection{Holes and escape rates}\label{sec:escape-setting}

Keeping $M$ fixed, replace each $R_i$ by a proper subrelation $\widetilde R_i\subseteq R_i$, and let $\widetilde T$ be the corresponding Markov tree-shift. We estimate the probability of avoiding the removed transitions by summing the measures of the corresponding cylinders and using the number of admissible patterns
in $\widetilde T$.

For the escape-rate statements only, we require that the chosen root distribution and nonsink transition matrices satisfy
\begin{equation}\label{eq:nonsink-full-support}
\begin{gathered}
p_\epsilon(a)>0\quad\text{for every }a\in A,\\
P_i(a,b)>0\quad\text{whenever }i\notin I_S\text{ and }A_i(a,b)=1.
\end{gathered}
\end{equation}
Apart from these positivity requirements, the root distribution and the nonsink transition matrices remain arbitrary. In particular, the probabilities assigned to allowed nonsink transitions need not be uniform. For $i\in I_S$, the matrix $P_i$ is already positive on every allowed transition. Condition \eqref{eq:nonsink-full-support} therefore ensures that $\mu$ has full support. No such additional positivity is assumed in Theorems \ref{thm:canonical-maximal-entropy} and \ref{thm:direction-dependent-maximizers}.

For each $i\in\Sigma$, let $\widetilde R_i\subseteq R_i$ be a proper relation on $A$, and let $\widetilde A_i$ be its corresponding $0$-$1$ matrix. Let $\widetilde T$ be the Markov tree-shift corresponding to the family $\widetilde{\mathcal R}=\{\widetilde R_i:i\in\Sigma\}$. For the escape-rate result, we assume that $\widetilde T$ is TT.

For each $i\in\Sigma$, define $H_i:=R_i\setminus\widetilde R_i$, and let $H:=\{H_i:i\in\Sigma\}$. We refer to $H$ as the \emph{hole}. In other words, $H_i$ consists of the transitions corresponding to the generator $i$ that are allowed in $T$ but forbidden in $\widetilde T$. For $n\geq1$, define the \emph{$n$-step survivor set} by
$$
E_n(H):=
\left\{
t\in T:
(t(w),t(wi))\notin H_i
\text{ for all }w,wi\in\Sigma_M^{\leq n}
\right\}.
$$
Since $H_i=R_i\setminus\widetilde R_i$ and $t\in T$, we have
$$
t\in E_n(H)
\quad\Longleftrightarrow\quad
t|_{\Sigma_M^{\leq n}}\in\widetilde T_{\Sigma_M^{\leq n}}.
$$
Therefore, $E_n(H)
=
\bigcup_{u\in\widetilde T_{\Sigma_M^{\leq n}}}[u],$ where the union is disjoint. Hence,
$$
\mu(E_n(H))
=
\sum_{u\in\widetilde T_{\Sigma_M^{\leq n}}}\mu([u]).
$$

The \emph{lower} and \emph{upper escape rates} of $H$ with respect to $\mu$ are
$$
\underline\rho_\mu(H):=\liminf_{n\to\infty}
 \left(-\frac{\log\mu(E_n(H))}{|\Sigma_M^{\leq n}|}\right),
 \qquad
 \overline\rho_\mu(H):=\limsup_{n\to\infty}
 \left(-\frac{\log\mu(E_n(H))}{|\Sigma_M^{\leq n}|}\right).
$$
If these quantities coincide, their common value is the \emph{escape rate} $\rho_\mu(H)$. We use the convention $-\log0=+\infty$, so the definitions also apply when $\mu(E_n(H))=0$. Under the present assumptions, however, properness of the restricted relations and full support of $\mu$ imply that $\mu(E_n(H))>0$ for every $n$. The normalization by $|\Sigma_M^{\leq n}|$ reflects the size of the observed finite subtree. Although the sets $E_n(H)$ are nested, this alone does not imply that the normalized logarithmic limit exists.

The following theorem gives the escape rate explicitly.
\begin{theorem}\label{thm:escape-rate}
Assume \eqref{eq:nonsink-full-support}, in addition to properness of the restricted relations and TT of $\widetilde T$. Then the escape rate exists and
$$
\rho_\mu(H)=\underline\rho_\mu(H)=\overline\rho_\mu(H)=h(T)-h(\widetilde T).
$$
\end{theorem}

For an explicit form, set $\widetilde M_\ell:=\widetilde A_{j_{\ell,1}}\cdots\widetilde A_{j_{\ell,|S_\ell|}}.$ Since the generator matrix is unchanged, the weights $\mathrm p_\ell$ are the same for $T$ and $\widetilde T$. Applying the topological entropy formula to both systems gives
$$
\rho_\mu(H)
=
\sum_{\ell=1}^m\frac{\mathrm p_\ell}{|S_\ell|}
\log\frac{\rho(M_\ell)}{\rho(\widetilde M_\ell)}.
$$
The TT assumption on $\widetilde T$ ensures that the corresponding cyclic products are primitive, so all the logarithms above are well defined. This formula is stated formally in Corollary~\ref{cor:escape-rate-formula}.

The proof relies on a uniform estimate for the measures of admissible cylinders: every admissible pattern on a sufficiently large finite subtree has the same leading exponential behavior. Summing these cylinder measures over the surviving patterns yields the topological entropy difference. Applying Theorem \ref{thm:canonical-maximal-entropy} to the restricted
system and comparing its measure-theoretic entropy with its normalized logarithmic pattern counts gives the required convergence of
these counts. Thus, the existence of the escape-rate limit is a consequence of the proof.

We recall the counting results and prove the measure-theoretic entropy estimates in Section \ref{sec:canonical-proof}, prove the Markov characterization in Section \ref{sec:Markov-rigidity}, and establish the cylinder estimates and the escape-rate formula in Section \ref{sec: escape rate}.

\section{Construction of the measure and its measure-theoretic entropy}\label{sec:canonical-proof}

We prove Theorem \ref{thm:canonical-maximal-entropy}. The argument separates the geometry of the generator tree from the probability calculations on its labeled edges. We first recall the counting results for the sinks, then verify that the cylinder weights define $\mu$ and compute its measure-theoretic entropy.

\subsection{Counting estimates for the sinks}\label{sec:geometry-counts}

Under the standing assumptions on $M$, the counting results in \cite[Lemma 3.3 and the proof of Theorem 1.3]{ban2026monoid} give, for each $1\leq\ell\leq m$, the following limits as $n\to\infty$:
\begin{equation}\label{eq:sink-count-limits}
\frac{\sum_{k=1}^n|\Sigma_M^{n;k,\ell}|(n-k+1)}{|\Sigma_M^{\leq n}|}
\longrightarrow\mathrm p_\ell,
\qquad
\frac{\sum_{k=1}^n|\Sigma_M^{n;k,\ell}|}{|\Sigma_M^{\leq n}|}
\longrightarrow0.
\end{equation}
The same counting argument shows that, as $n\to\infty$,
\begin{equation}\label{eq:nonsink-count-limit}
\frac{\lvert\{w\to wi:|wi|\leq n,\ i\notin I_S\}\rvert}{|\Sigma_M^{\leq n}|}
\longrightarrow0.
\end{equation}
Moreover, $|\Sigma_M^{\leq n}|\to\infty$ as $n\to\infty$, and $\mathrm p_\ell\geq0$. Since every non-root vertex has either an incoming generator in a sink or an incoming generator outside the sinks, we have
$$
|\Sigma_M^{\leq n}|-1
=
\sum_{\ell=1}^m
\sum_{k=1}^n
|\Sigma_M^{n;k,\ell}|(n-k+1)
+
\lvert\{w\to wi:|wi|\leq n,\ i\notin I_S\}\rvert.
$$
Dividing by $|\Sigma_M^{\leq n}|$ and using the limits above yields $\sum_{\ell=1}^m\mathrm p_\ell=1.$

\subsection{General Markov measures}\label{sec:general-Markov-measures}

We prove the construction and measure-theoretic entropy identities for arbitrary $q_\epsilon$ and $\widehat P_i$. Taking $q_\epsilon=p_\epsilon$ and $\widehat P_i=P_i$ then yields the corresponding results for $\mu$.

For the choices $q_\epsilon$ and $\widehat P_i$ in Section \ref{sec:canonical-setting}, let $\nu([u])$ be the cylinder weights defined there. We use the notation
\[
p_w^\nu(a):=\nu\{t\in T:t(w)=a\},
\qquad w\in\Sigma_M^*,\ a\in A,
\]
once these weights are shown to determine a measure $\nu$.
For each edge $w\to wi$, write
\[
H_\nu(w,i):=
-\sum_{a,b\in A}
p_w^\nu(a)\widehat P_i(a,b)\log\widehat P_i(a,b),
\]
with $0\log0=0$.

\begin{proposition}
\label{prop:competing-Markov-construction}
The cylinder weights defined in
Section~\ref{sec:canonical-setting} determine a Borel
probability measure $\nu$ on $T$. Its marginal distributions
satisfy
\[
p_\epsilon^\nu=q_\epsilon,
\qquad
p_{wi}^\nu=p_w^\nu\widehat P_i
\]
for every edge $w\to wi$. Moreover, for every $n\geq0$,
\begin{equation}\label{eq:competing-entropy-decomposition}
H_\nu(\Sigma_M^{\leq n})
=
-\sum_{a\in A}q_\epsilon(a)\log q_\epsilon(a)
+
\sum_{k=0}^{n-1}
\sum_{\substack{w\in\Sigma_M^k\\wi\in\Sigma_M^{k+1}}}
H_\nu(w,i),
\end{equation}
where $0\leq H_\nu(w,i)\leq\log|A|$.
\end{proposition}

\begin{proof}
We first claim that, for every $n\geq0$ and
$u\in T_{\Sigma_M^{\leq n}}$,
\[
\sum_{\substack{
v\in T_{\Sigma_M^{\leq n+1}}\\
v|_{\Sigma_M^{\leq n}}=u}}
\nu([v])
=
\nu([u]).
\]
Indeed, if $v|_{\Sigma_M^{\leq n}}=u$, then the definition
of the cylinder weights gives
\begin{align*}
\nu([v])
&=
q_\epsilon(v_\epsilon)
\prod_{k=0}^{n}
\prod_{\substack{w\in\Sigma_M^k\\wi\in\Sigma_M^{k+1}}}
\widehat P_i(v_w,v_{wi})
\\
&=
\left(
q_\epsilon(u_\epsilon)
\prod_{k=0}^{n-1}
\prod_{\substack{w\in\Sigma_M^k\\wi\in\Sigma_M^{k+1}}}
\widehat P_i(u_w,u_{wi})
\right)
\prod_{\substack{w\in\Sigma_M^n\\wi\in\Sigma_M^{n+1}}}
\widehat P_i(u_w,v_{wi})
\\
&=
\nu([u])
\prod_{\substack{w\in\Sigma_M^n\\wi\in\Sigma_M^{n+1}}}
\widehat P_i(u_w,v_{wi}).
\end{align*}
Here and below, an empty product equals $1$.
Since the labels at the new vertices can be chosen
independently subject to their relations with their
parents, we have
\[
\sum_{\substack{
v\in T_{\Sigma_M^{\leq n+1}}\\
v|_{\Sigma_M^{\leq n}}=u}}
\prod_{\substack{w\in\Sigma_M^n\\wi\in\Sigma_M^{n+1}}}
\widehat P_i(u_w,v_{wi})=
\prod_{\substack{w\in\Sigma_M^n\\wi\in\Sigma_M^{n+1}}}
\left(
\sum_{\substack{b\in A\\A_i(u_w,b)=1}}
\widehat P_i(u_w,b)
\right)
=1.
\]
The last equality follows from
\[
\sum_{\substack{b\in A\\A_i(u_w,b)=1}}
\widehat P_i(u_w,b)
=
\sum_{b\in A}\widehat P_i(u_w,b)
=
1,
\]
because $\widehat P_i$ is stochastic and vanishes on
forbidden transitions. Therefore,
\[
\sum_{\substack{
v\in T_{\Sigma_M^{\leq n+1}}\\
v|_{\Sigma_M^{\leq n}}=u}}
\nu([v])
=
\nu([u]).
\]
This proves the claim, including when $\nu([u])=0$.

Since $\sum_{a\in A}q_\epsilon(a)=1$, the consistency identity implies that the cylinder weights sum to one at every level. The Kolmogorov extension theorem therefore gives a Borel probability measure $\nu$ on $A^{\Sigma_M^*}$. Every forbidden edge transition has measure zero, so $\nu(T)=1$. Thus $\nu$ defines a Borel probability measure on $T$.

Next, we claim that, for every edge $w\to wi$ and
$a,b\in A$,
\[
\nu\{t\in T:t(w)=a,\ t(wi)=b\}
=
p_w^\nu(a)\widehat P_i(a,b).
\]
If $A_i(a,b)=0$, both sides are zero.
Suppose that $A_i(a,b)=1$, and put $k=|w|$.
Using the product formula and summing over the labels
at the other vertices of level $k+1$, we obtain
\begin{align*}
&\nu\{t\in T:t(w)=a,\ t(wi)=b\}
\\
&=
\sum_{\substack{
v\in T_{\Sigma_M^{\leq k+1}}\\
v_w=a,\ v_{wi}=b}}
\nu([v])
\\
&=
\sum_{\substack{
u\in T_{\Sigma_M^{\leq k}}\\u_w=a}}
\nu([u])\widehat P_i(a,b)
\prod_{\substack{
x\in\Sigma_M^k,\ xj\in\Sigma_M^{k+1}\\
xj\neq wi}}
\left(
\sum_{\substack{c\in A\\A_j(u_x,c)=1}}
\widehat P_j(u_x,c)
\right)
\\
&=
\widehat P_i(a,b)
\sum_{\substack{
u\in T_{\Sigma_M^{\leq k}}\\u_w=a}}
\nu([u])
\\
&=
p_w^\nu(a)\widehat P_i(a,b).
\end{align*}
This proves the claim.
Consequently,
\[
p_{wi}^\nu(b)
=
\sum_{a\in A}
\nu\{t\in T:t(w)=a,\ t(wi)=b\}=
\sum_{a\in A}p_w^\nu(a)\widehat P_i(a,b),
\]
so $p_{wi}^\nu=p_w^\nu\widehat P_i$.
The identity $p_\epsilon^\nu=q_\epsilon$ follows directly from the cylinder weights at level zero.

We now claim that $H_\nu(\Sigma_M^{\leq n})$ satisfies
\eqref{eq:competing-entropy-decomposition}.
For every $u\in T_{\Sigma_M^{\leq n}}$ with
$\nu([u])>0$, all factors in its product formula are positive, and hence
\[
\log\nu([u])
=
\log q_\epsilon(u_\epsilon)
+
\sum_{k=0}^{n-1}
\sum_{\substack{w\in\Sigma_M^k\\wi\in\Sigma_M^{k+1}}}
\log\widehat P_i(u_w,u_{wi}).
\]
Multiplying by $-\nu([u])$ and summing gives
\[
H_\nu(\Sigma_M^{\leq n})
=-\sum_{\substack{
u\in T_{\Sigma_M^{\leq n}}\\\nu([u])>0}}
\nu([u])\log q_\epsilon(u_\epsilon)-
\sum_{k=0}^{n-1}
\sum_{\substack{w\in\Sigma_M^k\\wi\in\Sigma_M^{k+1}}}
\sum_{\substack{
u\in T_{\Sigma_M^{\leq n}}\\\nu([u])>0}}
\nu([u])\log\widehat P_i(u_w,u_{wi}).
\]
Grouping the first sum by the root label yields
\[
-\sum_{\substack{
u\in T_{\Sigma_M^{\leq n}}\\\nu([u])>0}}
\nu([u])\log q_\epsilon(u_\epsilon)
=
-\sum_{\substack{a\in A\\q_\epsilon(a)>0}}
q_\epsilon(a)\log q_\epsilon(a).
\]
For each edge $w\to wi$, the joint distribution proved
above gives
\begin{align*}
-\sum_{\substack{
u\in T_{\Sigma_M^{\leq n}}\\\nu([u])>0}}
\nu([u])\log\widehat P_i(u_w,u_{wi})
&=
-\sum_{\substack{a,b\in A\\\widehat P_i(a,b)>0}}
\nu\{t:t(w)=a,\ t(wi)=b\}
\log\widehat P_i(a,b)
\\
&=
-\sum_{\substack{a,b\in A\\\widehat P_i(a,b)>0}}
p_w^\nu(a)\widehat P_i(a,b)
\log\widehat P_i(a,b)=H_\nu(w,i).
\end{align*}
With the convention $0\log0=0$, these identities give
\[
H_\nu(\Sigma_M^{\leq n})
=
-\sum_{a\in A}q_\epsilon(a)\log q_\epsilon(a)
+
\sum_{k=0}^{n-1}
\sum_{\substack{w\in\Sigma_M^k\\wi\in\Sigma_M^{k+1}}}
H_\nu(w,i),
\]
proving the claim.

Finally, by Jensen's inequality and the concavity of
$\log$, every probability row of $\widehat P_i$ satisfies
\[
0\leq
-\sum_{b\in A}\widehat P_i(a,b)\log\widehat P_i(a,b)
\leq\log|A|.
\]
Averaging with respect to $p_w^\nu$ gives
\[
0\leq H_\nu(w,i)\leq\log|A|.
\]
This completes the proof.
\end{proof}

\subsection{Transition matrices on the sinks}\label{sec:PF-details}

We now construct the vectors used in Section~\ref{sec:canonical-setting} and verify the properties of the transition matrices $P_i$ on the sinks.

For the right eigenvectors, set $\mathrm{r}_{\ell,1}:=\mathrm{r}_\ell,$ and define recursively
$$
\mathrm{r}_{\ell,s}
=
\frac{1}{\lambda_\ell}
A_{j_{\ell,s}}\mathrm r_{\ell,s+1},
\qquad
s=|S_\ell|,|S_\ell|-1,\ldots,2,
$$
where $\mathrm{r}_{\ell,|S_\ell|+1}:=\mathrm{r}_{\ell,1}$. Equation \eqref{eq:ev for M} gives $A_{j_{\ell,1}}\mathrm{r}_{\ell,2}
=
\lambda_\ell\mathrm{r}_{\ell,1}.$ Similarly, set $\mathrm{l}_{\ell,1}:=\mathrm{l}_\ell$ and define recursively
$$
\mathrm{l}_{\ell,s+1}
=
\frac{1}{\lambda_\ell}
\mathrm{l}_{\ell,s}A_{j_{\ell,s}},
\qquad
s=1,\ldots,|S_\ell|-1.
$$
Equation \eqref{eq:ev for M} implies $\mathrm{l}_{\ell,|S_\ell|}
A_{j_{\ell,|S_\ell|}}
=
\lambda_\ell\mathrm{l}_{\ell,1}.$ We extend both families periodically by setting $\mathrm{r}_{\ell,s+|S_\ell|}=\mathrm{r}_{\ell,s}$ and $\mathrm{l}_{\ell,s+|S_\ell|}=\mathrm{l}_{\ell,s}$
for all $s\geq1$. 

All vectors $\mathrm r_{\ell,s}$ and $\mathrm l_{\ell,s}$ are strictly positive. The right vectors are positive by properness of the relations and the backward recursion. For the left vectors, Property (H3) stated in Section \ref{sec: tree-shifts} implies that every cyclic rotation of the product defining $M_\ell$ is primitive. The cyclic relations show that $\mathrm l_{\ell,s}$ is a nonnegative left eigenvector of the cyclic product beginning with $A_{j_{\ell,s}}$, with eigenvalue $\lambda_\ell^{|S_\ell|}$. Moreover, $\mathrm l_{\ell,s}\neq0$, since otherwise the cyclic relations would imply $\mathrm l_{\ell,1}=0$. Perron--Frobenius theory therefore gives $\mathrm l_{\ell,s}>0$.

The transition matrices defined above have the following properties.

\begin{lemma}\label{lem:basic prop}
The following assertions hold.
\begin{itemize}
    \item[(1)] For each $i\in\Sigma$, $P_i$ is a stochastic matrix.
    
    \item[(2)] For $1\leq \ell\leq m$ and $1\leq s\leq |S_\ell|$, we have $\mathrm{l}_{\ell,s}\mathrm{r}_{\ell,s}=1$ and
    \[
    \sum_{a\in A}
    \mathrm{l}_{\ell,s}(a)\mathrm{r}_{\ell,s}(a)
    P_{j_{\ell,s}}(a,b)
    =
    \mathrm{l}_{\ell,s+1}(b)\mathrm{r}_{\ell,s+1}(b)
    \]
    for every $b\in A$.
    \item[(3)] For $1\leq \ell\leq m$, we have \[(P_{j_{\ell,1}}P_{j_{\ell,2}}\cdots P_{j_{\ell,|S_\ell|}})(a,b)=\frac{M_\ell(a,b)\mathrm{r}_{\ell,1}(b)}{\rho(M_\ell)\mathrm{r}_{\ell,1}(a)}\]
    for every $a,b\in A$. In particular, $P_{j_{\ell,1}}P_{j_{\ell,2}}\cdots P_{j_{\ell,|S_\ell|}}$ is primitive.
\end{itemize}
\end{lemma}

\begin{proof}
We prove the assertions separately.

\noindent\textbf{(1)}
Suppose first that $i\notin I_S$. Then $P_i$ is stochastic by its arbitrary admissible choice, so $\sum_bP_i(a,b)=1$. No particular distribution on the allowed successors is required.
Now suppose that $i=j_{\ell,s}\in I_{S_\ell}.$ Since $A_{j_{\ell,s}}\mathrm r_{\ell,s+1}
=
\lambda_\ell\mathrm r_{\ell,s},$ we have
\begin{align*}
\sum_{b\in A}P_i(a,b)
=
\frac{
\sum_{b\in A}A_i(a,b)\mathrm r_{\ell,s+1}(b)
}{
\lambda_\ell\mathrm r_{\ell,s}(a)
}=
\frac{
\left(A_i\mathrm r_{\ell,s+1}\right)(a)
}{
\lambda_\ell\mathrm r_{\ell,s}(a)
}
=
1.
\end{align*}
Hence, $P_i$ is a stochastic matrix for every $i\in\Sigma$.

\noindent\textbf{(2)} We first show that
$\mathrm l_{\ell,s}\mathrm r_{\ell,s}=1.$ Indeed, by the relations
\[
A_{j_{\ell,s}}\mathrm r_{\ell,s+1}
=
\lambda_\ell\mathrm r_{\ell,s}\quad\text{and}\quad
\mathrm l_{\ell,s}A_{j_{\ell,s}}
=
\lambda_\ell\mathrm l_{\ell,s+1},
\]
we obtain
\[
\lambda_\ell
\mathrm l_{\ell,s}\mathrm r_{\ell,s}=
\mathrm l_{\ell,s}
A_{j_{\ell,s}}
\mathrm r_{\ell,s+1}=
\lambda_\ell
\mathrm l_{\ell,s+1}
\mathrm r_{\ell,s+1}.
\]
Since $\lambda_\ell>0$, we get
$\mathrm l_{\ell,s}\mathrm r_{\ell,s}=\mathrm l_{\ell,s+1}\mathrm r_{\ell,s+1}.$
Thus,
\[
\mathrm l_{\ell,1}\mathrm r_{\ell,1}
=
\cdots
=
\mathrm l_{\ell,|S_\ell|}\mathrm r_{\ell,|S_\ell|}.
\]
Since
$
\mathrm l_{\ell,1}=\mathrm l_\ell,
\mathrm r_{\ell,1}=\mathrm r_\ell,$ and $\mathrm l_\ell\mathrm r_\ell=1,$ we have
$\mathrm l_{\ell,s}\mathrm r_{\ell,s}=1$ for every $1\leq s\leq |S_\ell|$.

Next, for every $b\in A$,
\begin{align*}
\sum_{a\in A}
\mathrm l_{\ell,s}(a)
\mathrm r_{\ell,s}(a)
P_{j_{\ell,s}}(a,b)
&=
\sum_{a\in A}
\mathrm l_{\ell,s}(a)
\mathrm r_{\ell,s}(a)
\frac{
A_{j_{\ell,s}}(a,b)
\mathrm r_{\ell,s+1}(b)
}{
\lambda_\ell
\mathrm r_{\ell,s}(a)
}
\\
&=
\frac{
\mathrm r_{\ell,s+1}(b)
}{
\lambda_\ell
}
\sum_{a\in A}
\mathrm l_{\ell,s}(a)
A_{j_{\ell,s}}(a,b)
\\
&=
\frac{
\mathrm r_{\ell,s+1}(b)
}{
\lambda_\ell
}
\left(
\mathrm l_{\ell,s}
A_{j_{\ell,s}}
\right)(b)
\\
&=
\frac{
\mathrm r_{\ell,s+1}(b)
}{
\lambda_\ell
}
\lambda_\ell
\mathrm l_{\ell,s+1}(b)
\\
&=
\mathrm l_{\ell,s+1}(b)
\mathrm r_{\ell,s+1}(b).
\end{align*}
\noindent\textbf{(3)}
If $|S_\ell|=1$, the product identity is exactly \eqref{eq:pm}. For $|S_\ell|\geq2$, the following expansion proves it. By the definition of matrix multiplication, we have
\begin{align*}
&
\left(
P_{j_{\ell,1}}P_{j_{\ell,2}}\cdots
P_{j_{\ell,|S_\ell|}}
\right)(a,b)
\\
={}&
\sum_{a_1,\ldots,a_{|S_\ell|-1}\in A}
P_{j_{\ell,1}}(a,a_1)
P_{j_{\ell,2}}(a_1,a_2)
\cdots
P_{j_{\ell,|S_\ell|}}(a_{|S_\ell|-1},b)\\
={}&
\sum_{a_1,\ldots,a_{|S_\ell|-1}\in A}
\frac{
A_{j_{\ell,1}}(a,a_1)\mathrm r_{\ell,2}(a_1)
}{
\lambda_\ell\mathrm r_{\ell,1}(a)
}
\cdots
\frac{
A_{j_{\ell,|S_\ell|}}(a_{|S_\ell|-1},b)
\mathrm r_{\ell,|S_\ell|+1}(b)
}{
\lambda_\ell
\mathrm r_{\ell,|S_\ell|}(a_{|S_\ell|-1})
}.
\end{align*}
Since $\{\mathrm r_{\ell,s}\}_{s=1}^{\infty}$ is periodic, $ \mathrm r_{\ell,|S_\ell|+1}
=
\mathrm r_{\ell,1}.$
Therefore, all the intermediate terms cancel, and hence
\begin{align*}
&
\left(
P_{j_{\ell,1}}P_{j_{\ell,2}}\cdots
P_{j_{\ell,|S_\ell|}}
\right)(a,b)
\\
={}&
\frac{
\mathrm r_{\ell,1}(b)
}{
\lambda_\ell^{|S_\ell|}
\mathrm r_{\ell,1}(a)
}
\sum_{a_1,\ldots,a_{|S_\ell|-1}\in A}
A_{j_{\ell,1}}(a,a_1)
\cdots
A_{j_{\ell,|S_\ell|}}(a_{|S_\ell|-1},b)
\\
={}&
\frac{
M_\ell(a,b)\mathrm r_{\ell,1}(b)
}{
\lambda_\ell^{|S_\ell|}
\mathrm r_{\ell,1}(a)
}.
\end{align*}
Since $\lambda_\ell^{|S_\ell|}=\rho(M_\ell),$ we obtain
\[
\left(
P_{j_{\ell,1}}P_{j_{\ell,2}}\cdots
P_{j_{\ell,|S_\ell|}}
\right)(a,b)
=
\frac{
M_\ell(a,b)\mathrm r_{\ell,1}(b)
}{
\rho(M_\ell)\mathrm r_{\ell,1}(a)
}.
\]

Moreover, for every $n\geq 1$,
\[
\left(
P_{j_{\ell,1}}P_{j_{\ell,2}}\cdots
P_{j_{\ell,|S_\ell|}}
\right)^n(a,b)
=
\frac{
M_\ell^n(a,b)\mathrm r_{\ell,1}(b)
}{
\rho(M_\ell)^n\mathrm r_{\ell,1}(a)
}.
\]
Since $M_\ell$ is primitive, there exists $N\in\mathbb N$ such that $M_\ell^N(a,b)>0$
for every $a,b\in A$. Since $\mathrm r_{\ell,1}$ is positive, it follows that
\[
\left(
P_{j_{\ell,1}}P_{j_{\ell,2}}\cdots
P_{j_{\ell,|S_\ell|}}
\right)^N(a,b)>0
\]
for every $a,b\in A$. Therefore,
$P_{j_{\ell,1}}P_{j_{\ell,2}}\cdots
P_{j_{\ell,|S_\ell|}}$
is primitive. This completes the proof.
\end{proof}

Apply Proposition~\ref{prop:competing-Markov-construction} with $q_\epsilon=p_\epsilon$ and $\widehat P_i=P_i$. The cylinder weights therefore define $\mu$, and its marginal distributions $p_w(a):=\mu\{t\in T:t(w)=a\}$ satisfy $p_{wi}=p_wP_i.$ Moreover,
$$
\mu\{t\in T:t(w)=a,\ t(wi)=b\}
=
p_w(a)P_i(a,b)
$$
for every edge $w\to wi$. These statements require only that the matrices $P_i$ are stochastic and assign positive probability only to allowed transitions. If \eqref{eq:nonsink-full-support} holds, the root distribution and every allowed transition have positive probability, so $\mu$ has full support.

We now examine the asymptotic behavior along a path that follows one of the sink cycles.

\begin{lemma}\label{lem:conv}
Let $1\leq \ell\leq m$, and let $v\in\Sigma_M^*$ be such that the path starting from $v$ follows the cycle $S_\ell$ beginning with $j_{\ell,1}$. For $n\geq 0$ and $1\leq s\leq |S_\ell|$, let
\[
w_{n,s}
=
v\left(j_{\ell,1}\cdots j_{\ell,|S_\ell|}\right)^n
j_{\ell,1}\cdots j_{\ell,s-1}.
\]
Then, for every $a\in A$,
\[
\lim_{n\to\infty}p_{w_{n,s}}(a)
=
\mathrm l_{\ell,s}(a)\mathrm r_{\ell,s}(a).
\]
\end{lemma}

\begin{proof}
Let $Q_\ell
=
P_{j_{\ell,1}}
P_{j_{\ell,2}}
\cdots
P_{j_{\ell,|S_\ell|}}.$
By Lemma \ref{lem:basic prop} (3), $Q_\ell$ is a primitive stochastic matrix. Moreover, from Lemma \ref{lem:basic prop} (2),
\[
\sum_{a\in A}
\mathrm l_{\ell,s}(a)\mathrm r_{\ell,s}(a)
P_{j_{\ell,s}}(a,b)
=
\mathrm l_{\ell,s+1}(b)\mathrm r_{\ell,s+1}(b),
\]
we obtain
\[
\bigl(\mathrm l_{\ell,1}(a)\mathrm r_{\ell,1}(a)\bigr)_{a\in A}
Q_\ell
=
\bigl(\mathrm l_{\ell,1}(a)\mathrm r_{\ell,1}(a)\bigr)_{a\in A}.
\]
Hence, $
\bigl(\mathrm l_{\ell,1}(a)\mathrm r_{\ell,1}(a)\bigr)_{a\in A}$
is the unique stationary probability vector of $Q_\ell$.

Since $Q_\ell$ is primitive, for every probability vector $q$,
\[
qQ_\ell^n
\longrightarrow
\bigl(\mathrm l_{\ell,1}(a)\mathrm r_{\ell,1}(a)\bigr)_{a\in A}
\qquad\text{as }n\to\infty.
\]
By the relation $p_{wi}=p_wP_i$, we have $p_{w_{n,1}}
=
p_vQ_\ell^n.$ Therefore,
\[
\lim_{n\to\infty}p_{w_{n,1}}(a)
=
\mathrm l_{\ell,1}(a)\mathrm r_{\ell,1}(a)
\]
for every $a\in A$.

Now let $2\leq s\leq |S_\ell|$. Again, using $p_{wi}=p_wP_i$, we have
\[
p_{w_{n,s}}
=
p_{w_{n,1}}
P_{j_{\ell,1}}
P_{j_{\ell,2}}
\cdots
P_{j_{\ell,s-1}}.
\]
Taking $n\to\infty$, we obtain
\begin{align*}
\lim_{n\to\infty}p_{w_{n,s}}
=\bigl(\mathrm l_{\ell,1}(a)\mathrm r_{\ell,1}(a)\bigr)_{a\in A}
P_{j_{\ell,1}}
\cdots
P_{j_{\ell,s-1}}=\bigl(\mathrm l_{\ell,s}(a)\mathrm r_{\ell,s}(a)\bigr)_{a\in A},
\end{align*}
where the last equality follows by repeatedly applying
\[
\sum_{a\in A}
\mathrm l_{\ell,r}(a)\mathrm r_{\ell,r}(a)
P_{j_{\ell,r}}(a,b)
=
\mathrm l_{\ell,r+1}(b)\mathrm r_{\ell,r+1}(b).
\]
Hence, for every $a\in A$ and $1\leq s\leq |S_\ell|$,
\[
\lim_{n\to\infty}p_{w_{n,s}}(a)
=
\mathrm l_{\ell,s}(a)\mathrm r_{\ell,s}(a).
\]
This completes the proof.
\end{proof}

\subsection{Measure-theoretic entropy decomposition and proof of Theorem \ref{thm:canonical-maximal-entropy}}\label{sec:canonical-entropy-proof}

For the measure $\mu$, write
\[
H_\mu(w,i):=
-\sum_{a,b\in A}p_w(a)P_i(a,b)\log P_i(a,b),
\qquad 0\log0=0.
\]
Also set
\[
H(p_\epsilon):=
-\sum_{a\in A}p_\epsilon(a)\log p_\epsilon(a),
\]
with $0\log0=0$.
Proposition~\ref{prop:competing-Markov-construction} gives
\begin{equation}\label{eq:separate}
H_\mu(\Sigma_M^{\leq n})
=
H(p_\epsilon)
+
\sum_{k=0}^{n-1}
\sum_{\substack{w\in\Sigma_M^k\\wi\in\Sigma_M^{k+1}}}
H_\mu(w,i),
\end{equation}
and $0\leq H_\mu(w,i)\leq\log|A|.$

\begin{proof}[Proof of Theorem~\ref{thm:canonical-maximal-entropy}]
By Equation \eqref{eq:separate}, we have
\[
H_\mu(\Sigma_M^{\leq n})
=
H(p_\epsilon)
+
\sum_{\substack{w\to wi\\ i\notin I_S}}
H_\mu(w,i)
+
\sum_{\ell=1}^m
\sum_{\substack{w\to wj_{\ell,s}\\
j_{\ell,s}\in I_{S_\ell}}}
H_\mu(w,j_{\ell,s}).
\]
All edge sums in this proof are over edges contained in $\Sigma_M^{\leq n}$. We consider the three terms separately. First, since $0\leq H(p_\epsilon)\leq\log|A|$, we get
\[
\lim_{n\to\infty}\frac{H(p_\epsilon)}{|\Sigma_M^{\leq n}|}=0.
\]
Next, by Proposition~\ref{prop:competing-Markov-construction}, we have
\[
0\leq H_\mu(w,i)\leq \log|A|.
\]
Hence,
\[
0
\leq
\frac{
\sum_{\substack{w\to wi\\ i\notin I_S}}
H_\mu(w,i)
}{
|\Sigma_M^{\leq n}|
}
\leq
\log|A|
\frac{
\left|\{w\to wi:|wi|\leq n,\ i\notin I_S\}\right|
}{
|\Sigma_M^{\leq n}|}.
\]
By Equation (\ref{eq:nonsink-count-limit}), the proportion of non-root vertices whose incoming generator is outside the sinks tends to zero as $n\to\infty$. Therefore,
\begin{equation}\label{thm:transient}
\lim_{n\to\infty}
\frac{
\sum_{\substack{w\to wi\\ i\notin I_S}}
H_\mu(w,i)
}{
|\Sigma_M^{\leq n}|}
=
0.
\end{equation}

It remains to consider the contribution from each sink $S_\ell$. Fix $1\leq\ell\leq m$. By Lemma \ref{lem:conv}, if
$w_{n,s}
=
v\left(
j_{\ell,1}\cdots j_{\ell,|S_\ell|}
\right)^n
j_{\ell,1}\cdots j_{\ell,s-1},$ then
\[
\lim_{n\to\infty} p_{w_{n,s}}(a)
=
\mathrm l_{\ell,s}(a)\mathrm r_{\ell,s}(a)
\]
for every $a\in A$. Hence, since $A$ is finite, as $n\to\infty$,
\begin{align}
H_\mu(w_{n,s},j_{\ell,s})
&=
-\sum_{a,b\in A}
p_{w_{n,s}}(a)
P_{j_{\ell,s}}(a,b)
\log P_{j_{\ell,s}}(a,b)
\nonumber\\
&\longrightarrow
-\sum_{a,b\in A}
\mathrm l_{\ell,s}(a)\mathrm r_{\ell,s}(a)
P_{j_{\ell,s}}(a,b)
\log P_{j_{\ell,s}}(a,b).
\label{thm:edgeconv}
\end{align}

We now calculate the measure-theoretic entropy over one complete cycle of $S_\ell$.
For $P_{j_{\ell,s}}(a,b)>0$, by the definition of $P_{j_{\ell,s}}$,
\begin{equation}\label{thm:eq1}
\log P_{j_{\ell,s}}(a,b)
=\log \mathrm r_{\ell,s+1}(b)-\log\lambda_\ell-\log \mathrm r_{\ell,s}(a).
\end{equation}
Therefore, applying Equation (\ref{thm:edgeconv}) and (\ref{thm:eq1}), we obtain
\begin{align*}
&-\sum_{a,b\in A}
\mathrm l_{\ell,s}(a)\mathrm r_{\ell,s}(a)
P_{j_{\ell,s}}(a,b)
\log P_{j_{\ell,s}}(a,b)
\\
={}&
\log\lambda_\ell
\sum_{a,b\in A}
\mathrm l_{\ell,s}(a)\mathrm r_{\ell,s}(a)
P_{j_{\ell,s}}(a,b)
\\
&+
\sum_{a,b\in A}
\mathrm l_{\ell,s}(a)\mathrm r_{\ell,s}(a)
P_{j_{\ell,s}}(a,b)
\log \mathrm r_{\ell,s}(a)
\\
&-
\sum_{a,b\in A}
\mathrm l_{\ell,s}(a)\mathrm r_{\ell,s}(a)
P_{j_{\ell,s}}(a,b)
\log \mathrm r_{\ell,s+1}(b).
\end{align*}
Since $P_{j_{\ell,s}}$ is stochastic and $\mathrm l_{\ell,s}\mathrm r_{\ell,s}=1,$
the first term is $\log\lambda_\ell$. Moreover,
\begin{align*}
\sum_{a,b\in A}
\mathrm l_{\ell,s}(a)\mathrm r_{\ell,s}(a)
P_{j_{\ell,s}}(a,b)
\log \mathrm r_{\ell,s}(a)=
\sum_{a\in A}
\mathrm l_{\ell,s}(a)\mathrm r_{\ell,s}(a)
\log \mathrm r_{\ell,s}(a),
\end{align*}
and, by the identity
\[
\sum_{a\in A}
\mathrm l_{\ell,s}(a)\mathrm r_{\ell,s}(a)
P_{j_{\ell,s}}(a,b)
=
\mathrm l_{\ell,s+1}(b)\mathrm r_{\ell,s+1}(b),
\]
we have
\begin{align*}
\sum_{a,b\in A}
\mathrm l_{\ell,s}(a)\mathrm r_{\ell,s}(a)
P_{j_{\ell,s}}(a,b)
\log \mathrm r_{\ell,s+1}(b)=
\sum_{b\in A}
\mathrm l_{\ell,s+1}(b)\mathrm r_{\ell,s+1}(b)
\log \mathrm r_{\ell,s+1}(b).
\end{align*}
Consequently,
\begin{align}
&-\sum_{a,b\in A}
\mathrm l_{\ell,s}(a)\mathrm r_{\ell,s}(a)
P_{j_{\ell,s}}(a,b)
\log P_{j_{\ell,s}}(a,b)
\nonumber\\
={}&
\log\lambda_\ell
+
\sum_{a\in A}
\mathrm l_{\ell,s}(a)\mathrm r_{\ell,s}(a)
\log \mathrm r_{\ell,s}(a)-
\sum_{a\in A}
\mathrm l_{\ell,s+1}(a)\mathrm r_{\ell,s+1}(a)
\log \mathrm r_{\ell,s+1}(a).
\label{thm:telescoping}
\end{align}
Summing \eqref{thm:telescoping} over $s=1,\ldots,|S_\ell|$, the last two terms cancel cyclically. Hence,
\begin{align}
-\sum_{s=1}^{|S_\ell|}
\sum_{a,b\in A}
\mathrm l_{\ell,s}(a)\mathrm r_{\ell,s}(a)
P_{j_{\ell,s}}(a,b)
\log P_{j_{\ell,s}}(a,b)
=
|S_\ell|\log\lambda_\ell
=
\log\rho(M_\ell).
\label{thm:cycleentropy}
\end{align}
Thus, the average measure-theoretic entropy along one complete cycle of $S_\ell$ is
\begin{equation}\label{thm:cycleaverage}
\frac{1}{|S_\ell|}
\log\rho(M_\ell).
\end{equation}

We next obtain a uniform bound without assuming that the initial distribution is stationary. Consider a sink segment
\[
 v_0\xrightarrow{j_{\ell,s}}v_1\xrightarrow{j_{\ell,s+1}}\cdots
 \xrightarrow{j_{\ell,s+L-1}}v_L.
\]
Using Equation (\ref{thm:eq1}) and $p_{v_{t+1}}=p_{v_t}P_{j_{\ell,s+t}}$ gives
\begin{align*}
 \sum_{t=0}^{L-1}H_\mu(v_t,j_{\ell,s+t})
 &=L\log\lambda_\ell
 +\sum_a p_{v_0}(a)\log\mathrm r_{\ell,s}(a)\\
 &\quad-\sum_a p_{v_L}(a)\log\mathrm r_{\ell,s+L}(a).
\end{align*}
Set $C_\ell:=\max_{1\leq s\leq|S_\ell|,\ a\in A}|\log\mathrm r_{\ell,s}(a)|<\infty$.
Then
\begin{equation}\label{thm:uniform}
 \left|\sum_{t=0}^{L-1}H_\mu(v_t,j_{\ell,s+t})-L\log\lambda_\ell\right|
 \leq2C_\ell.
\end{equation}
This estimate is uniform over the initial distribution, starting index, and length of the segment. Its derivation uses only $
p_{v_{t+1}}=p_{v_t}P_{j_{\ell,s+t}}.
$ It therefore holds for the marginal distributions of any Markov measure whose transition matrices on this sink are $P_{j_{\ell,s}}$, regardless of its root distribution or transition matrices in the other directions.

The sink edges of type $S_\ell$ in $\Sigma_M^{\leq n}$ split into
$\sum_{k=1}^n|\Sigma_M^{n;k,\ell}|$ chains of total length
$\sum_{k=1}^n|\Sigma_M^{n;k,\ell}|(n-k+1)$. Their edge sets are disjoint, even when their entrance vertices coincide. Summing Equation (\ref{thm:uniform}) yields
\begin{align*}
 \left|\sum_{\substack{1\leq s\leq|S_\ell|\\w\to wj_{\ell,s},\ |wj_{\ell,s}|\leq n}}
 H_\mu(w,j_{\ell,s})
 -\log\lambda_\ell\sum_{k=1}^n|\Sigma_M^{n;k,\ell}|(n-k+1)\right|\leq2C_\ell\sum_{k=1}^n|\Sigma_M^{n;k,\ell}|.
\end{align*}
Divide by $|\Sigma_M^{\leq n}|$ and apply Equation (\ref{eq:sink-count-limits}). We obtain
\begin{equation}\label{thm:sinkcontribution}
\lim_{n\to\infty}
\frac{
\sum_{\substack{
w\to wj_{\ell,s}\\
j_{\ell,s}\in I_{S_\ell}
}}
H_\mu(w,j_{\ell,s})
}{
|\Sigma_M^{\leq n}|}
=
\frac{\mathrm{p}_\ell}{|S_\ell|}
\log\rho(M_\ell).
\end{equation}

Combining Equation (\ref{thm:transient}) and (\ref{thm:sinkcontribution}), we obtain
\begin{align*}
h_\mu(T)
&=
\lim_{n\to\infty}
\frac{
H_\mu(\Sigma_M^{\leq n})
}{
|\Sigma_M^{\leq n}|}
=
\sum_{\ell=1}^m
\frac{\mathrm{p}_\ell}{|S_\ell|}
\log\rho(M_\ell)=h(T).
\end{align*}
This completes the proof.
\end{proof}

\section{Characterization of Markov measures realizing $h(T)$}\label{sec:Markov-rigidity}

We prove Theorem~\ref{thm:direction-dependent-maximizers}. Throughout this section, $\nu$, $q_\epsilon$, and $\widehat P_i$ are as defined in Section~\ref{sec:canonical-setting}, while $P_i$ denotes the transition matrices constructed there.

We first study the measure-theoretic entropy along one complete cycle of a sink and determine when the maximal value is attained. We then extend this estimate to finite paths with arbitrary initial distributions. Finally, we sum these estimates over all sink paths to obtain the measure-theoretic entropy of $\nu$. The indices along each sink are read modulo $|S_\ell|$, and we use the convention $0\log0=0$.

\subsection{Measure-theoretic entropy along a sink}
Fix a sink $S_\ell$. Let $q_{\ell,1},\ldots,q_{\ell,|S_\ell|}$ be probability vectors satisfying
$$
q_{\ell,s}\widehat P_{j_{\ell,s}}=q_{\ell,s+1},
\qquad
q_{\ell,|S_\ell|+1}=q_{\ell,1}.
$$
Thus, the distributions return to their initial value after one complete cycle of $S_\ell$. The next theorem gives an upper bound for the mean measure-theoretic entropy over this cycle and characterizes the equality case.

\begin{theorem}\label{thm:periodic-sink-comparison}
Fix $S_\ell$. Let $\widehat P_{j_{\ell,s}}$ be stochastic matrices supported by $A_{j_{\ell,s}}$, and let probability vectors $q_{\ell,s}$ satisfy
\[
 q_{\ell,s}\widehat P_{j_{\ell,s}}=q_{\ell,s+1},
 \qquad q_{\ell,|S_\ell|+1}=q_{\ell,1}.
\]
Then
\[
 -\frac1{|S_\ell|}\sum_{s=1}^{|S_\ell|}\sum_{a,b\in A}
 q_{\ell,s}(a)\widehat P_{j_{\ell,s}}(a,b)
 \log\widehat P_{j_{\ell,s}}(a,b)
 \leq\log\lambda_\ell.
\]
Equality holds if and only if, for every $1\leq s\leq|S_\ell|$,
\[
 \widehat P_{j_{\ell,s}}=P_{j_{\ell,s}},\qquad
 q_{\ell,s}(a)=\mathrm l_{\ell,s}(a)\mathrm r_{\ell,s}(a)
 \quad(a\in A).
\]
\end{theorem}

\begin{proof}
We first claim that, for every $s$ and $a\in A$,
\[
-\sum_{b\in A}
\widehat P_{j_{\ell,s}}(a,b)
\log\widehat P_{j_{\ell,s}}(a,b)
\leq
-\sum_{\substack{b\in A\\
\widehat P_{j_{\ell,s}}(a,b)>0}}
\widehat P_{j_{\ell,s}}(a,b)
\log P_{j_{\ell,s}}(a,b),
\]
with equality if and only if
$\widehat P_{j_{\ell,s}}(a,\cdot)
=P_{j_{\ell,s}}(a,\cdot)$.

Indeed, whenever $\widehat P_{j_{\ell,s}}(a,b)>0$,
we have $A_{j_{\ell,s}}(a,b)=1$, and hence
$P_{j_{\ell,s}}(a,b)>0$.
By Jensen's inequality,
\begin{align*}
\sum_{\substack{b\in A\\
\widehat P_{j_{\ell,s}}(a,b)>0}}
\widehat P_{j_{\ell,s}}(a,b)
\log\frac{P_{j_{\ell,s}}(a,b)}
{\widehat P_{j_{\ell,s}}(a,b)}
&\quad\leq
\log\left(
\sum_{\substack{b\in A\\
\widehat P_{j_{\ell,s}}(a,b)>0}}
\widehat P_{j_{\ell,s}}(a,b)
\frac{P_{j_{\ell,s}}(a,b)}
{\widehat P_{j_{\ell,s}}(a,b)}
\right)
\\
&\quad=
\log\left(
\sum_{\substack{b\in A\\
\widehat P_{j_{\ell,s}}(a,b)>0}}
P_{j_{\ell,s}}(a,b)
\right)
\leq0.
\end{align*}
Rearranging gives the claimed inequality.
Equality requires that the ratios
$P_{j_{\ell,s}}(a,b)/\widehat P_{j_{\ell,s}}(a,b)$
be constant over the positive entries of
$\widehat P_{j_{\ell,s}}(a,\cdot)$, and that
\[
\sum_{\substack{b\in A\\
\widehat P_{j_{\ell,s}}(a,b)>0}}
P_{j_{\ell,s}}(a,b)=1.
\]
Since both rows sum to one, this constant must be $1$,
and $P_{j_{\ell,s}}(a,b)=0$ at all remaining entries.
Thus equality holds exactly when the two rows agree.

For every transition with
$\widehat P_{j_{\ell,s}}(a,b)>0$, Equation (\ref{eq:pm})
gives
\[
-\log P_{j_{\ell,s}}(a,b)
=
\log\lambda_\ell
+\log\mathrm r_{\ell,s}(a)
-\log\mathrm r_{\ell,s+1}(b).
\]
Multiplying the claimed inequality by $q_{\ell,s}(a)$
and summing over $a$, we therefore obtain
\begin{align*}
&-\sum_{a,b\in A}
q_{\ell,s}(a)\widehat P_{j_{\ell,s}}(a,b)
\log\widehat P_{j_{\ell,s}}(a,b)
\\
&\quad\leq
\sum_{a,b\in A}
q_{\ell,s}(a)\widehat P_{j_{\ell,s}}(a,b)
\left(
\log\lambda_\ell
+\log\mathrm r_{\ell,s}(a)
-\log\mathrm r_{\ell,s+1}(b)
\right)
\\
&\quad=
\log\lambda_\ell
+\sum_{a\in A}q_{\ell,s}(a)\log\mathrm r_{\ell,s}(a)
-\sum_{b\in A}q_{\ell,s+1}(b)
\log\mathrm r_{\ell,s+1}(b),
\end{align*}
where the last equality uses stochasticity and
$q_{\ell,s}\widehat P_{j_{\ell,s}}=q_{\ell,s+1}$.
Summing over $s=1,\ldots,|S_\ell|$, the terms involving
the eigenvectors cancel by periodicity. Hence
\[
-\sum_{s=1}^{|S_\ell|}\sum_{a,b\in A}
q_{\ell,s}(a)\widehat P_{j_{\ell,s}}(a,b)
\log\widehat P_{j_{\ell,s}}(a,b)
\leq
|S_\ell|\log\lambda_\ell,
\]
which proves the required inequality.

Suppose now that equality holds.
Every row inequality above has a nonnegative difference
between its right and left sides. Thus equality in the
total sum implies
\[
\widehat P_{j_{\ell,s}}(a,\cdot)
=
P_{j_{\ell,s}}(a,\cdot)
\qquad\text{whenever }q_{\ell,s}(a)>0.
\]
Consequently, $q_{\ell,s}P_{j_{\ell,s}}
=
q_{\ell,s}\widehat P_{j_{\ell,s}}
=
q_{\ell,s+1}.$ Iterating over one cycle gives
\[q_{\ell,1}
P_{j_{\ell,1}}\cdots P_{j_{\ell,|S_\ell|}}
=
q_{\ell,1}.\]
By Lemma \ref{lem:basic prop}, this product is primitive
and its unique stationary probability vector is $\bigl(\mathrm l_{\ell,1}(a)
\mathrm r_{\ell,1}(a)\bigr)_{a\in A}.$
Therefore,
\[
q_{\ell,1}(a)
=
\mathrm l_{\ell,1}(a)\mathrm r_{\ell,1}(a).
\]
Applying Lemma \ref{lem:basic prop} (2) successively yields
\[
q_{\ell,s}(a)
=
\mathrm l_{\ell,s}(a)\mathrm r_{\ell,s}(a)
\qquad
(1\leq s\leq|S_\ell|,\ a\in A).
\]
These entries are strictly positive, so the row equalities
hold for every $a\in A$. Hence
$\widehat P_{j_{\ell,s}}=P_{j_{\ell,s}}$ for every $s$.

Conversely, if the matrices and probability vectors have
the stated form, Equation (\ref{thm:cycleentropy}) gives
equality. This completes the proof.
\end{proof}

\subsection{Measure-theoretic entropy estimates along finite paths}
For a probability vector $p$ on $A$, set
\[
 \mathcal H_\ell(p,s):=-\sum_{a,b\in A}p(a)\widehat P_{j_{\ell,s}}(a,b)
                              \log\widehat P_{j_{\ell,s}}(a,b).
\]
Thus $\mathcal H_\ell(p_w^\nu,s)=H_\nu(w,j_{\ell,s})$. For a fixed family on $S_\ell$, define
\begin{equation}\label{eq:periodic-entropy-maximum}
 \beta_\ell(\widehat P):=\max\left\{
 \frac1{|S_\ell|}\sum_{s=1}^{|S_\ell|}\mathcal H_\ell(q_{\ell,s},s):
 \begin{array}{l}
 q_{\ell,s}\text{ are probability vectors},\\
 q_{\ell,s}\widehat P_{j_{\ell,s}}=q_{\ell,s+1},\\
 q_{\ell,|S_\ell|+1}=q_{\ell,1}
 \end{array}\right\}.
\end{equation}
A stationary distribution of
$\widehat P_{j_{\ell,1}}\cdots\widehat P_{j_{\ell,|S_\ell|}}$ gives a family satisfying the stated relations. The set of such families is compact, and the function being maximized is continuous, so the maximum is attained. Theorem~\ref{thm:periodic-sink-comparison} gives
\begin{equation}\label{eq:periodic-maximum-bound}
 \beta_\ell(\widehat P)\leq\log\lambda_\ell,
 \quad\text{with equality if and only if }
 \widehat P_{j_{\ell,s}}=P_{j_{\ell,s}}\text{ for every }s.
\end{equation}

\begin{lemma}
\label{lem:arbitrary-sink-segments}
Fix the admissible transition matrices on $S_\ell$. For every $\varepsilon>0$ there is a finite constant $B_{\ell,\varepsilon}$ such that, for every starting index $s$, every initial probability vector $p_0$, and every integer $L\geq0$,
\begin{equation}\label{eq:arbitrary-segment-bound}
 \sum_{t=0}^{L-1}\mathcal H_\ell(p_t,s+t)
 \leq L\bigl(\beta_\ell(\widehat P)+\varepsilon\bigr)+B_{\ell,\varepsilon},
 \qquad p_{t+1}=p_t\widehat P_{j_{\ell,s+t}}.
\end{equation}
If $\widehat P_{j_{\ell,s}}\neq P_{j_{\ell,s}}$ for some $s$, there are constants $\delta_\ell>0$ and $B_\ell<\infty$ such that
\begin{equation}\label{eq:strict-segment-bound}
 \sum_{t=0}^{L-1}\mathcal H_\ell(p_t,s+t)
 \leq L(\log\lambda_\ell-\delta_\ell)+B_\ell.
\end{equation}
The constants may depend on the fixed transition matrices, but are independent of $p_0$, $s$, and $L$.
\end{lemma}

\begin{proof}
We first claim that, for every $\varepsilon>0$, there
exists $L_0\geq1$ such that
\[
\frac1L\sum_{t=0}^{L-1}\mathcal H_\ell(p_t,s+t)
\leq\beta_\ell(\widehat P)+\varepsilon
\]
for every starting index $s$, every initial probability
vector $p_0$, and every $L\geq L_0$, where
$p_{t+1}=p_t\widehat P_{j_{\ell,s+t}}$.
All indices along the sink are read modulo $|S_\ell|$.

Suppose not. Then there exists $\varepsilon>0$ such that,
for every $n\geq1$, we can choose $L_n\geq n$, a starting
index $s_n$, and an initial probability vector $p_0^{(n)}$
for which
\[
p_{t+1}^{(n)}
=p_t^{(n)}\widehat P_{j_{\ell,s_n+t}}
\qquad(0\leq t<L_n),
\]
and
\[
\frac1{L_n}\sum_{t=0}^{L_n-1}
\mathcal H_\ell(p_t^{(n)},s_n+t)
>\beta_\ell(\widehat P)+\varepsilon.
\]
Since $s_n\in\{1,\ldots,|S_\ell|\}$, we may pass to a
subsequence such that $s_n=s$ for every $n$.
Put $N_n=\lfloor L_n/|S_\ell|\rfloor$. Since $L_n\to\infty$ as $n\to\infty$, we also have
$N_n\to\infty$ as $n\to\infty$. For sufficiently large $n$, define
\[
q_{\ell,s+r}^{(n)}
:=\frac1{N_n}\sum_{k=0}^{N_n-1}
p_{k|S_\ell|+r}^{(n)}
\qquad(0\leq r<|S_\ell|).
\]
These are probability vectors on the finite set $A$.
Passing to a further subsequence, we may assume that, as $n\to\infty$,
\[
q_{\ell,s+r}^{(n)}\longrightarrow q_{\ell,s+r}
\qquad(0\leq r<|S_\ell|).
\]

We next claim that
\[
q_{\ell,s+r}\widehat P_{j_{\ell,s+r}}
=q_{\ell,s+r+1}
\qquad(0\leq r<|S_\ell|),
\]
where $q_{\ell,s+|S_\ell|}=q_{\ell,s}$.
For $0\leq r<|S_\ell|-1$,
\[
q_{\ell,s+r}^{(n)}\widehat P_{j_{\ell,s+r}}
=\frac1{N_n}\sum_{k=0}^{N_n-1}
p_{k|S_\ell|+r}^{(n)}\widehat P_{j_{\ell,s+r}}
=\frac1{N_n}\sum_{k=0}^{N_n-1}
p_{k|S_\ell|+r+1}^{(n)}
=q_{\ell,s+r+1}^{(n)}.
\]
For the last position,
\begin{align*}
q_{\ell,s+|S_\ell|-1}^{(n)}
\widehat P_{j_{\ell,s+|S_\ell|-1}}
-q_{\ell,s}^{(n)}
&=\frac1{N_n}\sum_{k=0}^{N_n-1}
\left(p_{(k+1)|S_\ell|}^{(n)}-p_{k|S_\ell|}^{(n)}\right)
\\&=\frac{p_{N_n|S_\ell|}^{(n)}-p_0^{(n)}}{N_n}
\longrightarrow0\qquad\text{as }n\to\infty.
\end{align*}
Taking limits as $n\to\infty$ proves the claim.

By linearity of $\mathcal H_\ell$ in its first argument
and the definition of $\beta_\ell(\widehat P)$, we have, as $n\to\infty$,
\begin{align*}
\frac1{N_n|S_\ell|}
\sum_{t=0}^{N_n|S_\ell|-1}
\mathcal H_\ell(p_t^{(n)},s+t)
&=\frac1{|S_\ell|}
\sum_{r=0}^{|S_\ell|-1}
\mathcal H_\ell(q_{\ell,s+r}^{(n)},s+r)
\\&\longrightarrow
\frac1{|S_\ell|}
\sum_{r=0}^{|S_\ell|-1}
\mathcal H_\ell(q_{\ell,s+r},s+r)
\leq\beta_\ell(\widehat P).
\end{align*}
Moreover,
\[
0\leq
\sum_{t=N_n|S_\ell|}^{L_n-1}
\mathcal H_\ell(p_t^{(n)},s+t)
\leq |S_\ell|\log|A|,
\qquad
\lim_{n\to\infty}\frac{N_n|S_\ell|}{L_n}=1.
\]
Therefore, as $n\to\infty$,
\[
\frac1{L_n}\sum_{t=0}^{L_n-1}
\mathcal H_\ell(p_t^{(n)},s+t)
\longrightarrow
\frac1{|S_\ell|}
\sum_{r=0}^{|S_\ell|-1}
\mathcal H_\ell(q_{\ell,s+r},s+r)
\leq\beta_\ell(\widehat P),
\]
contradicting the choice of the paths. This proves
the first claim.

For $L\geq L_0$, the claim gives
\[
\sum_{t=0}^{L-1}\mathcal H_\ell(p_t,s+t)
\leq L\bigl(\beta_\ell(\widehat P)+\varepsilon\bigr).
\]
For $0\leq L<L_0$,
\[
\sum_{t=0}^{L-1}\mathcal H_\ell(p_t,s+t)
\leq L\log|A|\leq L_0\log|A|.
\]
Since $\beta_\ell(\widehat P)\geq0$, taking
$B_{\ell,\varepsilon}=L_0\log|A|$ proves
Equation (\ref{eq:arbitrary-segment-bound}).

Finally, if $\widehat P_{j_{\ell,s}}\neq P_{j_{\ell,s}}$
for some $s$, Equation (\ref{eq:periodic-maximum-bound})
gives
\[
\delta_\ell
:=\frac{\log\lambda_\ell-\beta_\ell(\widehat P)}2>0.
\]
Applying Equation (\ref{eq:arbitrary-segment-bound})
with $\varepsilon=\delta_\ell$, we obtain
\[
\sum_{t=0}^{L-1}\mathcal H_\ell(p_t,s+t)
\leq L(\log\lambda_\ell-\delta_\ell)+B_{\ell,\delta_\ell}.
\]
Taking $B_\ell=B_{\ell,\delta_\ell}$ proves
Equation (\ref{eq:strict-segment-bound}).
\end{proof}

\subsection{Proof of Theorem~\ref{thm:direction-dependent-maximizers}}
The segment estimate can now be summed over the sink chains. The restriction to sinks with $\mathrm p_\ell>0$ is essential, since a sink with $\mathrm p_\ell=0$ makes no contribution to the normalized measure-theoretic entropy.

\begin{proof}[Proof of Theorem~\ref{thm:direction-dependent-maximizers}]
Suppose first that Equation (\ref{eq:positive-weight-Perron}) holds. By Proposition~\ref{prop:competing-Markov-construction}, as $n\to\infty$, the root contribution divided by $|\Sigma_M^{\leq n}|$
tends to zero, and the contribution from edges outside the sinks tends to zero by Equation (\ref{eq:nonsink-count-limit}). A sink with $\mathrm p_\ell=0$ contributes at most
\[
 \log|A|\sum_{k=1}^n|\Sigma_M^{n;k,\ell}|(n-k+1),
\]
whose normalized value tends to zero as $n\to\infty$ by Equation (\ref{eq:sink-count-limits}).

On each sink with $\mathrm p_\ell>0$, the matrices of $\nu$ equal $P_{j_{\ell,s}}$. The estimate in Equation (\ref{thm:uniform}) holds for every initial distribution, so it applies to $p_w^\nu$. As in the proof of Theorem~\ref{thm:canonical-maximal-entropy}, summing this estimate over the sink paths and using Equation (\ref{eq:sink-count-limits}) shows that the normalized contribution converges to $\mathrm p_\ell\log\lambda_\ell$ as $n\to\infty$. The error is at most $2C_\ell$ times the number of these paths, divided by the volume, and therefore tends to zero as $n\to\infty$. Consequently,
\[
\lim_{n\to\infty}\frac{H_\nu(\Sigma_M^{\leq n})}{|\Sigma_M^{\leq n}|}
 =\sum_{\ell=1}^m\mathrm p_\ell\log\lambda_\ell=h(T).
\]
In addition to the choices in Theorem~\ref{thm:canonical-maximal-entropy}, this allows arbitrary matrices on sinks with $\mathrm p_\ell=0$.

Conversely, suppose that $\mathrm p_\ell>0$ and
$\widehat P_{j_{\ell,s}}\neq P_{j_{\ell,s}}$ for some $s$.
By Lemma \ref{lem:arbitrary-sink-segments}, there exist
constants $\delta_\ell>0$ and $B_\ell<\infty$ such that
every path of length $L$ along $S_\ell$, with any initial
distribution, satisfies
\[
\sum_{t=0}^{L-1}\mathcal H_\ell(p_t,s+t)
\leq L(\log\lambda_\ell-\delta_\ell)+B_\ell.
\]
Fix these constants. Summing over the paths entering
$S_\ell$ gives
\[
\sum_{\substack{
1\leq s\leq|S_\ell|\\
w\to wj_{\ell,s},\ |wj_{\ell,s}|\leq n}}
H_\nu(w,j_{\ell,s})
\leq
(\log\lambda_\ell-\delta_\ell)
\sum_{k=1}^n|\Sigma_M^{n;k,\ell}|(n-k+1)
+B_\ell\sum_{k=1}^n|\Sigma_M^{n;k,\ell}|.
\]
Indeed, each path entering at level $k$ has length
$n-k+1$, and contributes at most
$(n-k+1)(\log\lambda_\ell-\delta_\ell)+B_\ell$.

Now fix $\varepsilon>0$. For every other sink $S_j$,
Equation (\ref{eq:arbitrary-segment-bound}) and
Equation (\ref{eq:periodic-maximum-bound}) give an
upper bound
\[
L\bigl(\beta_j(\widehat P)+\varepsilon\bigr)
+B_{j,\varepsilon}
\leq L(\log\lambda_j+\varepsilon)+B_{j,\varepsilon}
\]
for the measure-theoretic entropy along each path of length $L$.
Thus the total contribution from $S_j$ is at most
\[
(\log\lambda_j+\varepsilon)
\sum_{k=1}^n|\Sigma_M^{n;k,j}|(n-k+1)
+B_{j,\varepsilon}\sum_{k=1}^n|\Sigma_M^{n;k,j}|.
\]

Dividing by $|\Sigma_M^{\leq n}|$ and applying Equation (\ref{eq:sink-count-limits}), the upper bound
for $S_\ell$ converges, as $n\to\infty$, to
$\mathrm p_\ell(\log\lambda_\ell-\delta_\ell)$,
and that for each $S_j$ with $j\neq\ell$ converges to
$\mathrm p_j(\log\lambda_j+\varepsilon)$.
The terms containing $B_\ell$ and $B_{j,\varepsilon}$
tend to zero as $n\to\infty$.

The root contribution divided by $|\Sigma_M^{\leq n}|$ also tends to zero as $n\to\infty$. For the edges outside the sinks,
\[
0\leq
\frac{\displaystyle
\sum_{\substack{w\to wi,\ |wi|\leq n\\i\notin I_S}}
H_\nu(w,i)}
{|\Sigma_M^{\leq n}|}
\leq
\log|A|\,
\frac{\lvert\{w\to wi:|wi|\leq n,\ i\notin I_S\}\rvert}
{|\Sigma_M^{\leq n}|}
\longrightarrow0\qquad\text{as }n\to\infty
\]
by Equation (\ref{eq:nonsink-count-limit}).
Substituting all these bounds into
Equation (\ref{eq:competing-entropy-decomposition}),
dividing by $|\Sigma_M^{\leq n}|$, and taking the
upper limit as $n\to\infty$, we obtain
\[
\overline h_\nu(T)
\leq
\mathrm p_\ell(\log\lambda_\ell-\delta_\ell)
+\sum_{j\neq\ell}\mathrm p_j(\log\lambda_j+\varepsilon)
=
h(T)-\mathrm p_\ell\delta_\ell
+\varepsilon\sum_{j\neq\ell}\mathrm p_j.
\]
Here we used
$\sum_{j=1}^m\mathrm p_j\log\lambda_j=h(T)$.
Since $\delta_\ell$ is fixed and $\varepsilon>0$
is arbitrary, letting $\varepsilon\downarrow0$ gives
\[
\overline h_\nu(T)
\leq h(T)-\mathrm p_\ell\delta_\ell<h(T),
\]
where the strict inequality follows from
$\mathrm p_\ell>0$ and $\delta_\ell>0$.
This proves Equation (\ref{eq:strict-entropy-gap}),
and completes the characterization.
\end{proof}

\begin{corollary}
\label{cor:positive-weight-rigidity}
If $|A|\geq2$, there are infinitely many distinct Markov measures of maximal entropy on $T$.
\end{corollary}

\begin{proof}
Fix admissible transition matrices $\widehat P_i$
such that $\widehat P_{j_{\ell,s}}=P_{j_{\ell,s}}$
whenever $\mathrm p_\ell>0$, and vary the root
distribution $q_\epsilon$.
By Theorem \ref{thm:direction-dependent-maximizers},
every resulting measure has maximal entropy.
Different root distributions give different measures,
since their root marginals differ.
When $|A|\geq2$, there are infinitely many choices
of $q_\epsilon$, proving the assertion.
\end{proof}

These results concern only the Markov measures defined in Section \ref{sec:canonical-setting}; they neither assert uniqueness among all Borel probability measures nor impose any invariance assumption. In Section \ref{sec: escape rate}, the escape probabilities are computed with respect to a fixed measure $\mu$ satisfying Equation \eqref{eq:nonsink-full-support}. The equality $h_\nu(T)=h(T)$ alone does not provide the pointwise cylinder bounds required there, since an arbitrary root distribution or admissible transition matrix may assign zero mass to some allowed cylinders.

\section{Escape rates for holes}\label{sec: escape rate}

We prove Theorem~\ref{thm:escape-rate} for the hole $H$ and the restricted system $\widetilde T$ introduced in Section~\ref{sec:escape-setting}. The measure $\mu$ is any fixed measure defined in Section~\ref{sec:canonical-setting} satisfying Equation \eqref{eq:nonsink-full-support}, and $\widetilde T$ is assumed to be TT. We first estimate $\mu([u])$ for $u\in T_{\Sigma_M^{\leq n}}$ and then sum these estimates over $u\in\widetilde T_{\Sigma_M^{\leq n}}$.

\subsection{Estimates for cylinder measures}

We first establish a uniform estimate for all admissible cylinders of $T$. This estimate uses the standing assumptions on $T$ and Equation \eqref{eq:nonsink-full-support}, but does not require any assumption on the restricted system $\widetilde T$. Since the alphabet and the family of transition matrices are finite, the constant
$$
C_0
:=
\max\Bigl(
\{0\}
\cup
\{-\log P_i(a,b): i\notin I_S,\ A_i(a,b)=1\}
\Bigr)
$$
is finite. It is zero if there are no indices $i\notin I_S$. The root contribution is bounded by $C_\epsilon
:=
\max_{a\in A}(-\log p_\epsilon(a)),$ which is finite by Equation \eqref{eq:nonsink-full-support}.

\begin{lemma}\label{lem:escape-cylinder}
Assume Equation (\ref{eq:nonsink-full-support}). For every $\varepsilon>0$, there exists $N\in\mathbb{N}$ such that, for every $n\geq N$ and every $u\in T_{\Sigma_M^{\leq n}}$,
$$
\exp\left(-|\Sigma_M^{\leq n}|(h(T)+\varepsilon)\right)
\leq
\mu([u])
\leq
\exp\left(-|\Sigma_M^{\leq n}|(h(T)-\varepsilon)\right).
$$
More precisely, with $C_\ell:=\max_{s,a}|\log\mathrm r_{\ell,s}(a)|$, every such pattern satisfies
\begin{align*}
 &\left|-\log\mu([u])-\sum_{\ell=1}^m\log\lambda_\ell
       \sum_{k=1}^n|\Sigma_M^{n;k,\ell}|(n-k+1)\right|\\
 &\quad\leq C_\epsilon+C_0\,\lvert\{w\to wi:|wi|\leq n,\ i\notin I_S\}\rvert
       +2\sum_{\ell=1}^m C_\ell\sum_{k=1}^n|\Sigma_M^{n;k,\ell}|.
\end{align*}
\end{lemma}

\begin{proof}
Fix $n\in\mathbb{N}$ and
$u\in T_{\Sigma_M^{\leq n}}$. All edge sums in this proof are over edges contained in $\Sigma_M^{\leq n}$.
By the definition of $\mu$, we have
\begin{equation}\label{eq:escape-cylinder-measure}
-\log\mu([u])
=
-\log p_\epsilon(u_\epsilon)
-
\sum_{k=0}^{n-1}
\sum_{\substack{
w\in\Sigma_M^k\\
wi\in\Sigma_M^{k+1}
}}
\log P_i(u_w,u_{wi}).
\end{equation}

We first consider the terms corresponding to $i\notin I_S$.
Since $u\in T_{\Sigma_M^{\leq n}},$ we have $ A_i(u_w,u_{wi})=1$ whenever $w\in\Sigma_M^k$ and
$wi\in\Sigma_M^{k+1}$.
By Equation (\ref{eq:nonsink-full-support}) and the definition of $C_0$, we obtain
$$
0
\leq
-\log P_i(u_w,u_{wi})
\leq
C_0.
$$
Therefore, we get
\begin{align}
0
&\leq
-\sum_{k=0}^{n-1}
\sum_{ w\in\Sigma_M^k\atop wi\in\Sigma_M^{k+1},
i\notin I_S
}
\log P_i(u_w,u_{wi})
\nonumber\\
&\leq
C_0
\sum_{k=0}^{n-1}
\left|
\left\{
wi\in\Sigma_M^{k+1}:i\notin I_S
\right\}
\right|.
\label{eq:escape-nonsink}
\end{align}
By Equation (\ref{eq:nonsink-count-limit}), we have
$$
\lim_{n\to\infty}
\frac{
\displaystyle
\sum_{k=0}^{n-1}
\left|
\left\{
wi\in\Sigma_M^{k+1}:i\notin I_S
\right\}
\right|
}
{|\Sigma_M^{\leq n}|}
=
0.
$$
Thus, the contribution from the generators outside the sinks is
$o(|\Sigma_M^{\leq n}|)$, uniformly in
$u\in T_{\Sigma_M^{\leq n}}$.

We next consider the contribution from a sink $S_\ell$. For
$1\leq s\leq |S_\ell|$, we have
\[
A_{j_{\ell,s}}\mathrm{r}_{\ell,s+1}
=
\lambda_\ell \mathrm{r}_{\ell,s},
\]
where the second index is taken modulo $|S_\ell|$. Hence, for every
admissible transition,
\[
P_{j_{\ell,s}}(a,b)
=
\frac{\mathrm{r}_{\ell,s+1}(b)}
{\lambda_\ell \mathrm{r}_{\ell,s}(a)},
\]
and therefore
\begin{equation}\label{eq:escape-sink-transition}
-\log P_{j_{\ell,s}}(a,b)
=
\log\lambda_\ell
+\log \mathrm{r}_{\ell,s}(a)
-\log \mathrm{r}_{\ell,s+1}(b).
\end{equation}

Let $v_n=i_1\cdots i_n\in\Sigma_M^{n;k,\ell,r}.$
Then $i_k=j_{\ell,r}$, and the generators
$i_k,\ldots,i_n$ follow the cycle $S_\ell$. Writing
$v_q=i_1\cdots i_q$ for $0\leq q\leq n$, we obtain
\begin{align}
-\sum_{q=k}^{n}
\log P_{i_q}(u_{v_{q-1}},u_{v_q})
&=
(n-k+1)\log\lambda_\ell \nonumber\\
&\quad
+\log \mathrm{r}_{\ell,r}(u_{v_{k-1}})
-\log \mathrm{r}_{\ell,r+n-k+1}(u_{v_n}),
\label{eq:escape-telescoping}
\end{align}
where the second index is understood modulo $|S_\ell|$. By the definition of $C_\ell$ in the statement,
\begin{equation}\label{eq:esc_1}
|\log \mathrm{r}_{\ell,s}(a)|\leq C_\ell
\end{equation}
for every $a\in A$ and every $1\leq s\leq|S_\ell|$. Applying Equation (\ref{eq:escape-telescoping}) and Equation (\ref{eq:esc_1}), we obtain
\begin{equation}\label{eq:escape-telescope-bound}
\left|
-\sum_{q=k}^{n}
\log P_{i_q}(u_{v_{q-1}},u_{v_q})
-(n-k+1)\log\lambda_\ell
\right|
\leq
2C_\ell.
\end{equation}
Summing Equation (\ref{eq:escape-telescope-bound}) over all sink paths entering
$S_\ell$, we obtain
$$
-\sum_{\substack{w\to wi\\ i\in I_{S_\ell}}}
\log P_i(u_w,u_{wi})
=
\log\lambda_\ell
\sum_{k=1}^{n}
|\Sigma_M^{n;k,\ell}|(n-k+1)
+
O\left(
\sum_{k=1}^{n}|\Sigma_M^{n;k,\ell}|
\right),
$$
where the estimate is uniform in $u$. Combining the endpoint bounds with the root and nonsink terms gives the quantitative inequality in the statement. Dividing by $|\Sigma_M^{\leq n}|$ and applying Equation (\ref{eq:sink-count-limits}), we obtain
$$
\frac{
-\sum_{\substack{w\to wi\\ i\in I_{S_\ell}}}
\log P_i(u_w,u_{wi})
}{
|\Sigma_M^{\leq n}|}
\longrightarrow
\mathrm{p}_\ell\log\lambda_\ell
$$
as $n\to\infty$, uniformly in $u$. Combining this with the nonsink contribution and 
\[\lim_{n\to\infty}\frac{C_\epsilon}{|\Sigma_M^{\leq n}|}=0,\] we obtain
$$
-\frac{\log\mu([u])}{|\Sigma_M^{\leq n}|}
\longrightarrow
\sum_{\ell=1}^{m}\mathrm{p}_\ell\log\lambda_\ell=h(T)
$$
as $n\to\infty$, uniformly in $u\in T_{\Sigma_M^{\leq n}}$. This completes the proof.

\end{proof}

\subsection{Proof of Theorem~\ref{thm:escape-rate}}

We combine the uniform cylinder bounds with the asymptotic pattern counts to prove Theorem~\ref{thm:escape-rate}.

\begin{proof}[Proof of Theorem~\ref{thm:escape-rate}]
Let $\varepsilon>0$. By Lemma~\ref{lem:escape-cylinder}, there exists $N\in\mathbb{N}$ such that, for every $n\geq N$ and every
$u\in\widetilde T_{\Sigma_M^{\leq n}}$,
$$
e^{-|\Sigma_M^{\leq n}|(h(T)+\varepsilon)}
\leq
\mu([u])
\leq
e^{-|\Sigma_M^{\leq n}|(h(T)-\varepsilon)}.
$$
Since $\mu(E_n(H))=\sum_{u\in\widetilde T_{\Sigma_M^{\leq n}}}\mu([u]),$ we obtain
$$
|\widetilde T_{\Sigma_M^{\leq n}}|
e^{-|\Sigma_M^{\leq n}|(h(T)+\varepsilon)}
\leq
\mu(E_n(H))
\leq
|\widetilde T_{\Sigma_M^{\leq n}}|
e^{-|\Sigma_M^{\leq n}|(h(T)-\varepsilon)}.
$$
Taking logarithms and dividing by $|\Sigma_M^{\leq n}|$ gives
\begin{align*}
h(T)-\varepsilon
-\frac{\log|\widetilde T_{\Sigma_M^{\leq n}}|}
{|\Sigma_M^{\leq n}|}
\leq
-\frac{\log\mu(E_n(H))}
{|\Sigma_M^{\leq n}|}
\leq
h(T)+\varepsilon
-\frac{\log|\widetilde T_{\Sigma_M^{\leq n}}|}
{|\Sigma_M^{\leq n}|}.
\end{align*}
Since the generator matrix is unchanged, the restricted relations are proper, and $\widetilde T$ is TT, Theorem \ref{thm:canonical-maximal-entropy} applies to $\widetilde T$. Let $\widetilde\mu$ be a measure constructed by that theorem. Then, as $n\to\infty$, 
\[
\frac{H_{\widetilde\mu}(\Sigma_M^{\leq n})}{|\Sigma_M^{\leq n}|}
\longrightarrow h(\widetilde T),
\qquad
H_{\widetilde\mu}(\Sigma_M^{\leq n})
\leq\log|\widetilde T_{\Sigma_M^{\leq n}}|.
\]
Together with the definition of $h(\widetilde T)$, this gives
\[
h(\widetilde T)
\leq\liminf_{n\to\infty}
\frac{\log|\widetilde T_{\Sigma_M^{\leq n}}|}{|\Sigma_M^{\leq n}|}
\leq\limsup_{n\to\infty}
\frac{\log|\widetilde T_{\Sigma_M^{\leq n}}|}{|\Sigma_M^{\leq n}|}
=h(\widetilde T).
\]
Hence the normalized pattern counts converge to $h(\widetilde T)$ as $n\to\infty$. Taking lower and upper limits as $n\to\infty$ in the bounds above, we get
$$
h(T)-h(\widetilde T)-\varepsilon
\leq
\liminf_{n\to\infty}
\left(
-\frac{\log\mu(E_n(H))}
{|\Sigma_M^{\leq n}|}
\right)
$$
and
$$
\limsup_{n\to\infty}
\left(
-\frac{\log\mu(E_n(H))}
{|\Sigma_M^{\leq n}|}
\right)
\leq
h(T)-h(\widetilde T)+\varepsilon.
$$
Since $\varepsilon>0$ is arbitrary, $\underline\rho_\mu(H)=\overline\rho_\mu(H)=h(T)-h(\widetilde T)$. In particular,
$$
\lim_{n\to\infty}
-\frac{\log\mu(E_n(H))}
{|\Sigma_M^{\leq n}|}
=
h(T)-h(\widetilde T).
$$
This completes the proof.
\end{proof}

\subsection{The role of the positivity assumption}

Theorem \ref{thm:canonical-maximal-entropy} permits zero probabilities on allowed nonsink transitions, but the escape formula cannot hold for every such choice. For example, take
\[
M=\begin{pmatrix}1&1\\0&1\end{pmatrix},\quad A_1=A_2=\begin{pmatrix}1&1\\1&1\end{pmatrix},\quad
 P_1=\begin{pmatrix}1&0\\1&0\end{pmatrix},\quad
 P_2=\frac12\begin{pmatrix}1&1\\1&1\end{pmatrix}
\]
on labels $\{a,b\}$, and choose any strictly positive root distribution. The unique sink $S_1$ has index set $I_{S_1}=\{2\}$, with $\mathrm p_1=1$. Let
$\widetilde A_1=\left(\begin{smallmatrix}0&1\\1&1\end{smallmatrix}\right)$ and $\widetilde A_2=A_2$. Both systems satisfy Property (H3): every allowed product of two label matrices is positive, and multiplication by further matrices preserves positivity. Their topological entropies are both $\log2$. However, under $\mu$ the labels at $1$ and $11$ are both $a$ almost surely. The hole forbids the direction-$1$ transition $(a,a)$, so $\mu(E_n(H))=0$ for every $n\geq2$. The escape rate is $+\infty$, rather than the topological entropy difference zero. This does not contradict Theorem~\ref{thm:escape-rate}, since Equation (\ref{eq:nonsink-full-support}) fails.

\subsection{The spectral formula and an example}

Combining Theorem \ref{thm:escape-rate} with the topological entropy formula gives the following explicit expression for the escape rate.

\begin{corollary}\label{cor:escape-rate-formula}
Under the assumptions of Theorem~\ref{thm:escape-rate}, for each $1\leq \ell\leq m$, let $\widetilde M_\ell
=\widetilde A_{j_{\ell,1}}\cdots\widetilde A_{j_{\ell,|S_\ell|}}.$ Then
$$
\rho_\mu(H)
=
\sum_{\ell=1}^{m}
\frac{\mathrm{p}_\ell}{|S_\ell|}
\log
\frac{\rho(M_\ell)}
{\rho(\widetilde M_\ell)}.
$$

\end{corollary}

\begin{proof}
The TT assumption on $\widetilde T$ implies that every $\widetilde M_\ell$ is primitive, by applying Property (H3) to repetitions of the sink word. In particular, $\rho(\widetilde M_\ell)>0$, so the logarithms are defined. By Theorem~\ref{thm:escape-rate}, $\rho_\mu(H)=h(T)-h(\widetilde T).$ The topological entropy formulas for $T$ and $\widetilde T$ give
$$
h(T)
=
\sum_{\ell=1}^{m}
\frac{\mathrm{p}_\ell}{|S_\ell|}
\log\rho(M_\ell)\quad\text{and}\quad
h(\widetilde T)
=
\sum_{\ell=1}^{m}
\frac{\mathrm{p}_\ell}{|S_\ell|}
\log\rho(\widetilde M_\ell).
$$
Therefore,
$$
\rho_\mu(H)
=
\sum_{\ell=1}^{m}
\frac{\mathrm{p}_\ell}{|S_\ell|}
\left(
\log\rho(M_\ell)
-
\log\rho(\widetilde M_\ell)
\right)=
\sum_{\ell=1}^{m}
\frac{\mathrm{p}_\ell}{|S_\ell|}
\log
\frac{\rho(M_\ell)}
{\rho(\widetilde M_\ell)}.
$$

\end{proof}

Notice that the quantities $\mathrm p_\ell$ depend only on the underlying matrix $M$ and are therefore the same for $T$ and $\widetilde T$.

We conclude the section with a simple example illustrating the escape-rate formula in Corollary~\ref{cor:escape-rate-formula}.

\begin{example}
Let $\Sigma=\{1,2\}$ and
\[
M=\begin{pmatrix}0&1\\1&0\end{pmatrix}.
\]
Then $\rho(M)=1$, the unique sink $S_1$ has index set $I_{S_1}=\{1,2\}$, $|S_1|=2$, and $\mathrm p_1=1$. Let $A=\{a,b,c\}$ and set
\[
A_1=A_2=
\begin{pmatrix}
1&1&0\\
1&0&1\\
1&1&0
\end{pmatrix}.
\]
The tree-shift $T$ is not full, since the transition $(a,c)$ is forbidden in both directions. The directed graph of $A_1$ is strongly connected and has the self-loop
$(a,a)$, so $A_1$ is primitive. Since $A_1=A_2$, Property (H3) follows, and $T$ is TT. Every row sum of $A_1$ is $2$, so
\[
\rho(A_1)=2,\qquad M_1=A_1A_2=A_1^2,\qquad
\rho(M_1)=4,\qquad h(T)=\log2.
\]
For the measure $\mu$, choose any strictly positive root distribution. Taking $\mathrm r_{1,1}=\mathrm r_{1,2}=(1,1,1)^{\mathsf T}$ in Equation (\ref{eq:pm}) gives $P_1=P_2=\frac12A_1$.
Thus Equation (\ref{eq:nonsink-full-support}) holds.

Now let $H_1=\{(b,a)\}$ and $H_2=\emptyset.$ The corresponding restricted matrices are
\[
\widetilde A_1=
\begin{pmatrix}
1&1&0\\
0&0&1\\
1&1&0
\end{pmatrix},
\qquad
\widetilde A_2=A_2=
\begin{pmatrix}
1&1&0\\
1&0&1\\
1&1&0
\end{pmatrix}.
\]
Thus $(b,a)$ is forbidden in direction $1$ but remains allowed in direction $2$. Since the restricted relations are proper, this transition occurs in some labeling of
$\widetilde T$ in direction $2$. 

We next verify that $\widetilde T$ is TT. Direct calculation gives
\[
(\widetilde A_1\widetilde A_2)^2=
\begin{pmatrix}
7&4&3\\
3&2&1\\
7&4&3
\end{pmatrix}>0,
\qquad
(\widetilde A_2\widetilde A_1)^2=
\begin{pmatrix}
4&4&2\\
6&6&2\\
4&4&2
\end{pmatrix}>0.
\]
Every admissible generator word alternates between $1$ and $2$, so every admissible product of four restricted matrices is positive. Both restricted matrices have no
zero column, so multiplication by further matrices preserves positivity. Therefore, Property (H3) holds with $N_0=4$, and $\widetilde T$ is TT.

Moreover,
\[
\widetilde M_1=\widetilde A_1\widetilde A_2=
\begin{pmatrix}
2&1&1\\
1&1&0\\
2&1&1
\end{pmatrix}.
\]
Its characteristic polynomial is $x(x^2-4x+2)$, and hence
\[
\rho(\widetilde M_1)=2+\sqrt2,
\qquad
h(\widetilde T)=\frac12\log(2+\sqrt2).
\]
By Corollary \ref{cor:escape-rate-formula},
\[
\rho_\mu(H)
=\log2-\frac12\log(2+\sqrt2)
=\frac12\log\frac{4}{2+\sqrt2}>0.
\]
Thus the escape-rate formula applies even when the hole produces different transition restrictions in different generator directions.
\end{example}

\section{Acknowledgment}
Ban is partially supported by the National Science and Technology Council, ROC (Contract No. NSTC 114-2115-M-004-003-MY2). Lai is partially supported by the National Science and Technology Council, ROC (Contract No. NSTC 114-2115-M-182-003-MY3). All authors thank the National Center for Theoretical Sciences for partial support.

{\bf Conflict of Interest:} NO.

{\bf Data Availability:} The data that support the findings of this study are available from the corresponding author, [C.-Y. Tsai], upon reasonable request.

\bibliographystyle{amsplain}
\bibliography{name}


\end{document}